\documentclass[12pt,a4paper]{article}

\usepackage{amsmath,amssymb,amsthm}
\usepackage{mathtools}
\usepackage{xcolor}
\usepackage{geometry}
\usepackage{setspace}
\usepackage{microtype}
\usepackage[hidelinks]{hyperref}

\usepackage{fontspec}
\theoremstyle{definition}
 
\newcommand{\FF}{\mathbb{F}}
\newcommand{\Irr}{\mathcal{I}} 

\newcommand{\wt}{\omega}       
\newcommand{\wf}{\operatorname{w}} 

\newtheorem{theorem}{Theorem}
\newtheorem{lemma}[theorem]{Lemma}

\theoremstyle{definition}
\theoremstyle{remark} 

\newtheorem{corollary}{Corollary}

\begin{document}

\begin{center}
    {\Large \textbf{On the Number of Prime Factors of a Polynomial}}\\[0.3em]
    {\large Saed Shorrosh}
\end{center}

\begin{abstract}
We study the number $\pi_q(n,k)$ of monic polynomials of degree $n$ over a fixed finite field
$\mathbb F_q$ having exactly $k$ distinct irreducible factors. Using a two-variable saddle-point
analysis of the associated generating function, we establish a uniform asymptotic formula in the
range
\[
    c_0\log n\le k\le c_q\frac{n}{(\log n)^2},
\]
where $c_0,c_q>0$ depend only on $q$. The formula has relative error $O_q(1/L)$, with
$L=\log\!\bigl(n/(k\log(k+1))\bigr)$. Together with the polynomial Sathe--Selberg theorem for
smaller $k$, this provides asymptotic estimates throughout $1\le k\le c_q n/(\log n)^2$. The proof
adapts the Hildebrand--Tenenbaum saddle-point method to the polynomial setting. It estimates
the saddle point and evaluates a double Cauchy integral to obtain the asymptotic formula. The main
theorem, including existence and uniqueness of the saddle point, is formally verified in Lean. The Lean formalization will be made publicly available in a subsequent version of this paper.
\end{abstract}

\section{Introduction}

In this paper we study the function field analogue of the \emph{$k$-almost-prime counting function}
\[
\pi(x,k)\coloneqq \#\{\, n\le x : \wt(n)=k\,\},
\]
where $\wt(n)$ is the number of \emph{distinct} prime factors of $n$. Landau gave the
asymptotic for fixed $k$:
\[
    \pi(x,k) \sim \frac{x}{\log x}\,\frac{(\log\log x)^{k-1}}{(k-1)!}
    \qquad \text{\cite[Chap.~V]{Landau1909}; see also \cite[\S I.6]{Tenenbaum2015}.}
\]

When $k$ varies with $x$, the situation is subtler. The Sathe-Selberg
\cite{Sathe1953,Selberg1954,Tenenbaum2015} theorem shows that
\begin{equation}
    \pi(x,k)
    = \frac{x}{\log x}\,\frac{(\log\log x)^{k-1}}{(k-1)!}\,
      F\!\left(\frac{k-1}{\log\log x}\right)
      \left(1+O_C\!\left(\frac{k}{(\log\log x)^2}\right)\right)
      \label{eq:SatheSelberg}
\end{equation}
uniformly for $1\le k\le C\,\log\log x$ (any fixed $C>0$), where
\[
F(z)\coloneqq \frac{1}{\Gamma(z+1)}\prod_{p}\Bigl(1+\frac{z}{p-1}\Bigr)\!\Bigl(1-\frac{1}{p}\Bigr)^z.
\]

We use natural logarithms and write $\log_1 x=\log x$ and $\log_{j+1}x=\log(\log_j x)$
for $j\ge 1$ whenever the right-hand side is defined.

Hensley \cite{Hensley1987} found an asymptotic formula that is valid in a wider range. He
proved that
\begin{equation*}
    \pi(x,k)= F\left(\frac{k}{\log \log x}\right ) \frac{x}{\log x} \frac{(\log_{2}x)^{k-1}}{(k-1)!}\exp\left\{- \frac{1}{2}k \left(\frac{\log_3x}{\log_2x}\right)^{2}\right \}\left(1+O \left(\frac{1}{\sqrt{\log_3 x}} \right)\right)
\end{equation*}
holds uniformly for $1\leq k \ll \frac{(\log_{2}x)^2}{(\log_3x)^{3/2}\log_{4}x} $ and sufficiently large $x$. 
A major advance of Hildebrand-Tenenbaum \cite{HT1988} extended the uniformity far beyond this range,
via a saddle-point analysis of the bivariate Dirichlet series
\[
F(r,\sigma)\coloneqq \sum_{n\ge 1}\frac{r^{\wt(n)}}{n^\sigma}
= \prod_{p}\Bigl(1+\frac{r}{p^\sigma-1}\Bigr), \qquad
f(r,\sigma)\coloneqq \log F(r,\sigma),
\]
together with the stationary point $(\rho,\alpha)$ determined by
\[
\sum_{p}\frac{1}{p^{\alpha}-1+\rho}=\frac{k}{\rho},
\qquad
\sum_{p}\frac{\rho\log p}{(1-p^{-\alpha})(p^{\alpha}-1+\rho)}=\log x,
\]
i.e. $\nabla\Phi(\rho,\alpha)=0$, where $\Phi(r,\sigma)=f(r,\sigma)-k\log r+\sigma\log x$. Writing $L\coloneqq \log\!\bigl(\frac{\log x}{k\log(k+1)}\bigr)$ and
$\wf(t)\coloneqq \Gamma(t)t^{-t}e^{t}$, they proved
\[
\pi(x,k)=
\frac{\rho^{-k}\,x^{\alpha}\,F(\rho,\alpha)}{k\,(\log x)\,\wf(k)\,\wf(\rho)}
\left(1+O\!\left(\frac{1}{L}\right)\right)
\]
\emph{uniformly for} $1\leq k\le \dfrac{\log x}{(\log\log x)^2}$, which is close to the maximal interesting range.
Kerner \cite{Kerner2002} subsequently found an asymptotic formula for $\pi(x,k)$ that holds in the range
\[
k\le
\left(1+\frac{1-\varepsilon}{\log_2 x}\right)
\frac{\log x}{\log_2 x},
\]
for every fixed $\varepsilon>0$.

\subsection{The polynomial setting}

Fix a prime power $q$. Let $\FF_q$ be the finite field with $q$ elements and $\FF_q[T]$ the
polynomial ring. Every monic polynomial factors uniquely, up to the order of the factors, into
monic irreducibles (``primes''). The degree gives a natural size parameter. Define $\Irr$ to be the
set of irreducible (prime) monic polynomials and
\[
\pi_q(n)\coloneqq \#\{\,P\in \Irr: \deg P=n\,\}.
\]
The \emph{prime polynomial theorem} \cite[Thm.~2.2]{Rosen2002} states
\[
\pi_q(n)=\frac{q^n}{n}+O\!\left(\frac{q^{n/2}}{n}\right),
\qquad \text{so in particular } \pi_q(n)\sim \frac{q^n}{n}.
\]

For $k\ge 1$ we analogously define
\[
\pi_q(n,k)\coloneqq \#\{\,f\in\FF_q[T]: f \text{ monic, } \deg f=n,\ \wt(f)=k\,\},
\]
where $\wt(f)$ counts distinct irreducible factors of $f$. For fixed $q$, we also write $\pi(n)$ and
$\pi(n,k)$ for $\pi_q(n)$ and $\pi_q(n,k)$, respectively. In the fixed-$k$ regime one has the
Landau-type asymptotic~\cite{Cohen1969}
\[
\pi_q(n,k)\sim \frac{q^n}{n}\,\frac{(\log n)^{k-1}}{(k-1)!}
\qquad (n\to\infty,\ k \ \text{fixed}).
\]
There is also a Sathe-Selberg analogue, proved by Afshar and
Porritt~\cite{AfsharPorritt2019}:
for any $C>1$, uniformly for $n\ge 2$ and $1\le k\le C\log n$,
\begin{equation}\label{Sathe-Selberg - poly}
    \pi_q(n,k)=\frac{q^{n}}{n}\,\frac{(\log n)^{k-1}}{(k-1)!}
\left(
  F\!\left(\frac{k-1}{\log n}\right)
  + O_C\!\left(\frac{k}{(\log n)^2}\right)
\right),
\end{equation}

where
\[
F(z)=\frac{1}{\Gamma(1+z)}\prod_{P\in \Irr}\Bigl(1+\frac{z}{q^{\deg P}-1}\Bigr)\!\Bigl(1-\frac{1}{q^{\deg P}}\Bigr)^{\!z}.
\]
Note that, by \cite[Remark~2.11]{AfsharPorritt2019}, this formula holds for all polynomials counted
by their number of distinct irreducible factors, and not only in the squarefree case.

For $\Omega(f)$, which counts irreducible factors with multiplicity, Hwang~\cite{Hwang1998}
obtained uniform asymptotics for fixed $q$ over the full range of $k$, and Datta~\cite{Datta2023}
treated much of this range by a different method. For a smaller range of $k$, Elboim and
Gorodetsky~\cite[Corollary~1.1]{ElboimGorodetsky2022} obtained an asymptotic uniform also in $q$.

There are no results in the function-field literature pushing the uniformity for $\pi_q(n,k)$ far
beyond $k\asymp \log n$ in the fixed-$q$ regime. The primary contribution of this paper is to adapt
the Hildebrand-Tenenbaum saddle-point method to $\FF_q[T]$, thereby extending the uniform range to
\[
c_0\log n \ \le\ k \ \le\  c_q\,\frac{n}{(\log n)^2}\,,
\]
whose upper endpoint is the natural translation of the integer bound
$k\le \frac{\log x}{(\log\log x)^2}$ under the dictionary $\log x \leftrightarrow n\log q$. Here
$c_0>0$ is a sufficiently large constant depending only on $q$. The complementary range
$1\le k<c_0\log n$ is covered by the polynomial Sathe-Selberg formula \eqref{Sathe-Selberg - poly}.

\subsection{Generating Functions and the Saddle Point}

We begin by formalizing the counting functions and their associated generating series, which will
serve as the foundation for the saddle-point analysis. Let
$\mathcal{M} = \bigcup_{n\geq0} \mathcal{M}_{n}$ denote the set of all monic polynomials in
$\FF_q[T]$, where $\mathcal{M}_n$ is the subset of polynomials of exact degree $n$. We define the
counting function
\begin{equation*}
        \pi(n,k) = \sum_{\substack{f\in \mathcal{M}_{n} \\ 
        \omega(f)= k}}1 \quad \text{and the generating function} \quad 
        F(z,u) = \sum_{f\in \mathcal{M}}z^{\omega(f)}u^{\deg(f)}.
\end{equation*}

By unique factorization, for $z\in\mathbb C$ and $|u|<1/q$ we have the Euler product
\begin{equation*}
    F(z,u)=\prod_{P\in \Irr}\left(1+\frac{zu^{\deg(P)}}{1-u^{\deg(P)}}\right ) = \prod_{d=1}^{\infty
    }\left( 1+\frac{zu^{d}}{1-u^{d}} \right)^{\pi(d)}.
\end{equation*}
Both the defining series and this product converge absolutely in this region. Indeed, since $\pi(d)\le q^d$,
\begin{equation*}
    \sum_{P\in\Irr}\frac{|z||u|^{\deg(P)}}{1-|u|^{\deg(P)}}
    \leq \frac{|z|}{1-|u|}\sum_{d=1}^{\infty}(q|u|)^d<\infty.
\end{equation*}
The corresponding product with $|z|$ and $|u|$ majorizes the absolute values of the terms in the
defining series.

For $r>0$ and $0<\kappa<1/q$, let $f(r,\kappa)=\log F(r,\kappa)$ be the real logarithm.
For complex $(z,u)$ as in Lemma~\ref{lem:basicbound} with $0<|u|<1/q$, define $f(z,u)$
by continuing the logarithm along $s\mapsto F(z,su)$, $0\leq s\leq1$, starting with $f(z,0)=0$.
Here $F(z,0)=1$, and for $0<s\leq1$ each Euler factor is nonzero by \eqref{2.2},
so absolute convergence gives $F(z,su)\ne0$ along the path.
Taking the partial derivatives, we have
\begin{align*}
    f_{z} &=\sum_{P\in\Irr}\frac{u^{\deg(P)}}{1-u^{\deg(P)}+zu^{\deg(P)}} = \sum_{d=1}^{\infty}\frac{\pi(d)u^{{d}}}{1-u^{d}+zu^{d}},\\
    f_{u}&=  \sum_{P\in\Irr} \frac{\deg(P)zu^{\deg(P)-1}}{(1-u^{\deg(P)})(1-u^{\deg(P)}+zu^{\deg(P)})} = \sum_{d=1}^{\infty} \frac{dzu^{d-1}\pi(d)}{(1-u^{d})(1-u^{d}+zu^{d})}.
\end{align*}

Using a Rankin-type argument, we get for any $r>0$ and $0 < \kappa < 1/q$:
\begin{equation*}
    \pi(n,k) = \sum_{\substack{f\in \mathcal{M}_{n}\\ \omega(f)=k }}1  \leq \sum_{f\in \mathcal{M}}r^{\omega(f)-k}\kappa^{\deg(f)-n} = r^{-k}\kappa^{-n}F(r,\kappa).
\end{equation*}
Since this bound holds for all such parameters $\kappa, r$, we can take the infimum to obtain:
\begin{equation*}
    \pi(n,k)\leq \inf_{r,\kappa} r^{-k}\kappa^{-n}F(r,\kappa).
\end{equation*}

Therefore, we expect that the saddle point $(\rho,\alpha)$ is the solution of the system of equations:
\begin{equation}
\left\{
\begin{aligned} \label{equations}
&f_{z}=\sum_{d=1}^{\infty}\frac{\pi(d)\kappa^{{d}}}{1-\kappa^{d}+r\kappa^{d}} = \frac{k}{r} \\
&f_{u}=\sum_{d=1}^{\infty}\frac{d\kappa^{d-1}r \pi(d)}{(1-\kappa^{d})(1-\kappa^{d}+\kappa^{d}r)}  = \frac{n}{\kappa} 
\end{aligned}
\right. 
\end{equation}
and we expect that $\pi(n,k)$ is well-approximated by $\rho^{-k}\alpha^{-n}F(\rho,\alpha)$.

\subsection{Main Results}

By studying the behavior of $F(z,u)$ around the saddle point $(\rho, \alpha)$ we prove:

\begin{theorem}\label{thm:main}
Fix a prime power $q$. There exist constants $c_0,c_q>0$, depending only on $q$, with $c_0$
sufficiently large and $c_q$ sufficiently small, such that the following holds. Let $n\ge2$ and let
$k$ be an integer satisfying
\[
    c_0\log n\le k\le c_q\frac{n}{(\log n)^2}.
\]
Let $(\rho,\alpha)$ be the unique solution of \eqref{equations} with $\rho>0$ and
$q^{-2}<\alpha<q^{-1}$, and define
 $L\coloneqq \log\!\bigl(\frac{n}{k\log(k+1)}\bigr)$ and $ \wf(t)\coloneqq \Gamma(t)t^{-t}e^{t}$. Then

\begin{equation}\label{Thm:1.1}
    \pi(n,k) = \frac{\rho^{-k}\,\alpha^{-n}\,F(\rho,\alpha)}{n\,k \wf(k) \wf(\rho)} \left(1+ O\left(\frac{1}{L} \right) \right).
\end{equation}
Moreover, for each fixed $A>0$, if also $k\le A\sqrt n$, then
\begin{equation}\label{Thm:1.2}
     \pi(n,k) = \frac{q^n}{n}\cdot \rho F(\rho) \cdot \frac{(\log n)^k}{k!}\exp\{k(\delta-\log(1+\delta))\}\left(1+O\left(\frac{1}{\log n }\right) \right),
\end{equation}
    where $\delta =\frac{\rho-k/\log n}{k/\log n}$.
\end{theorem}
The implied constant in \eqref{Thm:1.1} may depend on $q$, and that in \eqref{Thm:1.2} may also
depend on $A$. The lower bound $k\ge c_0\log n$ applies to both formulas.
We choose $c_0\ge10$ large enough for the estimates in Section~\ref{sec:integral_eval}, and
$c_q\le C_q\log 2$, where $C_q$ is the constant in Lemma~\ref{lem:eq_existence}; the same $c_q$ is
used in Lemma~\ref{lemma : approx large k}.

For $1\le k<c_0\log n$, we use \eqref{Sathe-Selberg - poly} directly. In particular, since $F$ is
positive and bounded away from zero on compact subintervals of $[0,\infty)$, it gives
\[
    \pi(n,k)=\frac{q^n}{n}\frac{(\log n)^{k-1}}{(k-1)!}
    F\!\left(\frac{k-1}{\log n}\right)
    \left(1+O_q\!\left(\frac{1}{\log n}\right)\right)
\]
uniformly in this range. 
We record four consequences of the theorem together with the polynomial Sathe-Selberg formula in the
smaller-$k$ range. Write $y=k/\log n$, $y_1=k/L$, and
$\xi=n/(y_1\log(y_1+2))$, and put
\[
M=\log\left(C\frac{\xi\log\xi}{L}\right),\qquad
R=\frac{1}{L^2}+\frac{1}{L\log(y_1+2)}
\]
where $C=e^{\log_2q-\gamma}$ and $\gamma$ is the Euler--Mascheroni constant. Their proofs appear at the end of Section~\ref{sec:integral_eval}.

\begin{corollary}\label{cor:small-k}
There exist positive constants $A,B$, depending only on $q$, such that, for
each fixed $K>0$ and sufficiently large $n$, uniformly for
$1\le k\le K(\log n)^2$, we have
\begin{equation}\label{cor:1}
    \pi(n,k) = F(y) \frac{q^{n}}{n}\frac{(\log n)^{k-1}}{(k-1)!}e^{-kh/2}\left(1+O_{q,K}\left(\frac{1}{\log n}+\frac{k}{ (\log n)^2 }\right)\right),
\end{equation}
where
\[
    h=\frac{\log(2+Ay\log y)\log(2+By\log y)}{(\log n)^2}.
\]
In particular, the relative error tends to zero when $k=o((\log n)^2)$.
\end{corollary}

\begin{corollary}\label{cor:large-k}
For sufficiently large $n$ and $(\log n)^2\leq k\leq c_q n/(\log n)^2$, we have
\[
    \pi(n,k)=\frac{q^n}{nk!}\exp\left\{k\left(\log M+\frac1M+O(R)\right)\right\}.
\]
\end{corollary}

\begin{corollary}\label{cor:consecutive-k}
For sufficiently large $n$ and $1\leq k$ with $k+1\leq c_q n/(\log n)^2$, we have
\[
    \frac{\pi(n,k+1)}{\pi(n,k)}=\frac{L}{k}\left(1+O\left(\frac{\log L}{L}\right)\right).
\]
\end{corollary}

\begin{corollary}\label{cor:degree-shift}
For all sufficiently large $n$, $1\leq k\leq c_q n/(\log n)^2$, and integers $1\leq i\leq n$, we have
\[
    \frac{\pi(n+i,k)}{\pi(n,k)}=q^i\left(1+\frac{i}{n}\right)^{k/L-1}
    \exp\left\{O\left(\frac{1}{L}+\frac{ki\log L}{nL^2}\right)\right\}.
\]
\end{corollary}

\subsection{Outline of the Method}

To prove Theorem~\ref{thm:main}, we analyze the bivariate generating function $F(z,u)$ associated
with the joint distribution of the degree and the number of prime factors of a polynomial. By
applying Cauchy's integral formula in two variables, we can extract the coefficients $\pi_q(n,k)$.
The core analytical difficulty lies in estimating this double integral accurately.

To do so, we shift the contours of integration to pass through a saddle point $(\rho, \alpha)$ that
strictly controls the exponential growth of the integrand. The remainder of this paper is
structured as follows. In Section~\ref{sec:generating_funcs}, we formally define the generating
functions and establish the existence and uniqueness of the saddle point. In
Section~\ref{sec:local_expansions}, we derive tight local bounds and Taylor expansions near this
saddle point. In Section~\ref{sec:integral_eval}, we evaluate the Cauchy integrals to extract the
main asymptotic and explicitly bound the error terms.
\section{Properties of the Saddle Point}
\label{sec:generating_funcs}
For \(t>0\), write \(\bar t:=\max\{t,10\}\). Throughout the paper, we will use the following estimates:
\begin{equation}\label{FCB}
    \pi(d) \asymp  q^{d}/d,
\end{equation}
and
\begin{equation}\label{SCB}
    |\pi(d)- \frac{q^{d}}{d}| \ll q^{d/2}/d,
\end{equation}
mentioned earlier.
\begin{lemma}\label{lem:basicbound}
       Let $z=re^{i\theta}$ with $|\theta|\leq1/2$. Let $u=\kappa e^{it}$ with $0<\kappa \leq \frac{1}{q}$
       and $|t|\leq \frac{\log q}{2\log(r+2)}$. The following estimates hold:
       \begin{equation}\label{2.1}
           \left |\frac{1}{u^{d}}+z-1 \right | \gg \bar{r},
       \end{equation}
       for every integer \(d\) satisfying
\[
1\leq d\leq\frac{\log r}{\log q},
\]
       and
       \begin{equation}\label{2.2}
           \left |\frac{1}{u^{d}}+z-1 \right | \gg \frac{1}{\kappa ^{d}},
       \end{equation}
       for every integer $d\geq 1$.
\end{lemma}
\begin{proof}
If $1\leq d\leq \frac{\log r}{\log q}$, then $r\geq q \geq 2$, and
  \begin{equation*}
      0\leq|td|=d|t|\leq \frac{\log r}{2\log (r+2)}\leq 1\leq \frac{\pi}{2}.
  \end{equation*}
  Therefore, we obtain
  \begin{equation}\label{2.3}
       |\tfrac{1}{u^{d}}+z-1|\geq \Re(\tfrac{1}{u^{d}}+z-1) = \frac{\cos(td)}{\kappa ^d}+r\cos(\theta) -1  \geq \cos(td)q^{d}-1 +r\cos(\theta ),
  \end{equation}
  and
  \begin{equation}\label{2.4}
      \cos(td)2^{d}-1 \geq 2\cos(1)-1 > 0.
  \end{equation}
From \eqref{2.3}  and \eqref{2.4} we conclude that  
\begin{equation*}
    |\tfrac{1}{u^{d}}+z-1| \geq r\cos(\theta )+2 \cos(1)-1\geq r\cos(1/2)+ 2\cos(1)-1\gg \bar{r}.
\end{equation*}
This proves \eqref{2.1}.
Let $d\geq 1$.
If $r\leq 1$, then
\begin{equation*}
    |z-1|^2 = r^2-2r\cos(\theta )+1 \leq   r^2 +1 \leq 2.
\end{equation*}
Hence, $|z-1| \leq \sqrt{2}$, and we arrive at
\begin{equation*}
        \left |\frac{1}{u^{d}} +z -1\right|\geq \frac{1}{\kappa ^{d}}  - |z-1| \geq \frac{1}{\kappa ^{d}} -\sqrt{2} \gg \frac{1}{\kappa ^{d}}.
    \end{equation*}
    The last inequality is true because
    \begin{equation*}
         \left|\frac{\tfrac{1}{\kappa ^{d}} -\sqrt{2}}{\tfrac{1}{\kappa ^{d}}}\right|  =\left | 1- \sqrt{2}\kappa ^{d}\right|\geq 1 -\frac{\sqrt{2}}{q^{d}}\geq 1- \frac{1}{\sqrt{2}}.
    \end{equation*}
        If $d\geq \tfrac{\log (2r)}{\log q}$ and $r\geq 1$, then
        \begin{equation*}
             |z-1|^2 = r^{2}-2 r\cos(\theta )+1 \leq 2r^{2}.
        \end{equation*}
        Therefore, $|z-1|\leq \sqrt{2}r$, and we obtain
        \begin{equation*}
        \left|\frac{1}{u^{d}}+z-1\right | \geq \frac{1}{\kappa ^{d}}-|z-1| \geq \frac{1}{\kappa ^{d}} - \sqrt{2}r \gg \frac{1}{\kappa ^{d}}.
    \end{equation*}
    The last inequality is true because
    \begin{equation*}
        \left | \frac{\frac{1}{\kappa ^{d}}-\sqrt{2}r}{\frac{1}{\kappa ^{d}}}  \right| = \left | 1 - \sqrt{2}r\kappa ^{d}\right| \geq 1 -\frac{\sqrt{2}r}{q^{\tfrac{\log (2r)}{\log q}}} = 1-\frac{1}{\sqrt{2}}.
    \end{equation*}
    If $ d\leq \frac{\log (2r)}{\log q}$ and $r\geq 1$, then 
    \begin{equation*}
        \left| \frac{1}{u^{d}}+z-1  \right| \geq \Re\left (\frac{1}{u^{d}}+z-1 \right ) = \frac{\cos(td)}{\kappa ^{d}}+r\cos(\theta)-1.
    \end{equation*}
    Furthermore, since
    \begin{equation*}
         |td|\leq \frac{\log (2r)}{2\log(r+2)}\leq 3/4 \quad \text{ and } \quad |\theta|\leq 1/2,
    \end{equation*}
    we obtain
    \begin{equation*}
        \left|\frac{1}{u^{d}}+z-1\right| \geq \frac{\cos(3/4)}{\kappa^d}+\cos(1/2)-1  \geq \frac{1}{2\kappa ^{d}}.
    \end{equation*}
    Indeed, since \(\kappa^{-d}\geq q^d\geq2\), we have
\begin{align*}
&\frac{\cos(3/4)}{\kappa^d}+\cos(1/2)-1
   -\frac{1}{2\kappa^d} \\
&
=\frac{\cos(3/4)-1/2}{\kappa^d}
  -\bigl(1-\cos(1/2)\bigr) \\
&
\geq
2\left(\cos(3/4)-\frac12\right)
-\bigl(1-\cos(1/2)\bigr)>0.
\end{align*}
This proves \eqref{2.2}.
\end{proof}

With these elementary inequalities established, we can now estimate the partial derivatives of the
generating function $f(z,u)$.

\begin{lemma}\label{lem:diffbounds}
Let $z=re^{i\theta}$ with $|\theta|\leq1/2$. Let $u=\kappa e^{it}$ with
$(\tfrac{1}{q})^c\leq \kappa < \frac{1}{q}$ for some $c>1$ and $|t|\leq \frac{\log q}{2\log(r+2)}$.
The following estimates hold uniformly in $z,u$, and $q$:
\begin{align}
    f_{z} &= \log \left( \frac{1}{1-qu}\right) + \log_{2}q-\log_{2}\bar{r}-\gamma +O\left(\frac{\log q}{\log \bar{r}} + |1-qu| \left( \frac{\log \bar{r}}{\log q}\right) \right), \label{eq:fz} \\[1em]
    f_{zz} &= O\left(\frac{\log q}{\bar{r}\log \bar{r}}\right), \label{eq:fzz} \\[1em]
    f_{u} &= \frac{zq}{1-qu}+O\left(rq \left (\frac{\log \bar{r}}{\log q}+1\right) \right ), \label{eq:fu} \\[1em]
    f_{uu} &= \frac{zq^2}{(1-qu)^2}+ O \left(rq^{2c} \left[ \left(\frac{\log \bar{r}}{\log q}\right)^2 +1\right] \right), \label{eq:fuu} \\[1em]
    f_{zu} &= \frac{q}{1-qu}+ O\left(q^c \left( \frac{\log \bar{r}}{\log q}+1 \right)\right). \label{eq:fzu}
\end{align}
The implied constants depend on $c$.
\end{lemma}
\begin{proof}
By a direct computation via the Euler product, we have
\begin{equation*}
  f_z = \sum_{d=1}^{\infty} \frac{\pi(d) u^{d}}{1+u^{d}(z-1)}.
\end{equation*}
Put $X= \frac{\log r}{\log q}$.
We look at two ranges. For small $d$, we care about the contribution of $z$. For large $d$, the term
$u^{d}z$ becomes negligible, and the intuition is
\begin{equation*}
    \sum_{d\geq X} \frac{\pi(d) u^{d}}{1+u^{d}(z-1)} \approx \sum_{d\geq X} \frac{q^{d}u^d}{d}.
\end{equation*}
Guided by this intuition, we rigorously estimate the derivatives. For $d<X$,
Lemma~\ref{lem:basicbound} and \eqref{FCB} give
\begin{align}\label{smallDBound}
    &\left| \sum_{d< X}\frac{\pi(d) u^{d}}{1+u^{d}(z-1)}\right| =\left| \sum_{d< X}\pi(d)\left(\frac{1}{\tfrac{1}{u^{d}}+(z-1)}\right)\right|\ll \frac{1}{\bar{r}}\sum_{d\leq X}\frac{q^{d}}{d}\ll \frac{\log q}{\log \bar{r}}.
\end{align}
Next, we treat the $d\geq X$ range. By the triangle inequality, we get
\begin{equation}\label{eq:triangle_bound}
     \left |\sum_{d \geq X}\frac{\pi(d)u^{d}}{1+u^{d}(z-1)} -  \sum_{d \geq X}\frac{q^{d}u^{d}}{d}\right| \leq \left | \sum_{d \geq X}\frac{(\pi(d)-\tfrac{q^{d}}{d})u^{d}}{1+u^{d}(z-1)}  \right|+ \left|\sum_{d \geq X} \left(\frac{q^{d}u^{d}}{d+du^{d}(z-1)} - \frac{q^{d}u^{d}}{d}\right)\right|,
\end{equation}
and, using Lemma~\ref{lem:basicbound}, we get
   \begin{equation}\label{eqmulti}
\begin{split}
\left|
  \sum_{d\ge X}\left(
  \frac{q^{d}u^{d}}{d+d u^{d}(z-1)} - \frac{q^{d}u^{d}}{d}\right)
\right|
&= |z-1|\,
   \left|
     \sum_{d\ge X}
     \frac{q^{d}u^{2d}}{d+d u^{d}(z-1)}
   \right| \\[2pt]
&\le |z-1|\,
   \sum_{d\ge X}
   \frac{q^{d}\kappa^{d}}{d\,\bigl|\,1/u^{d}+z-1\,\bigr|} \\[2pt]
&\ll |z-1|\,
   \sum_{d\ge X}
   \frac{1}{dq^d}.
\end{split}
\end{equation}
For $r>10$, this is
\begin{equation*}
    \ll |z-1|\,
   \frac{q\log q}{r\log r\,(q-1)}
 \;\ll\; \frac{\log q}{\log r}.
\end{equation*}
    For general $r>0$, we also have
    \begin{equation*}
        |z-1| \sum_{d\geq X} \frac{\tfrac{1}{q^{d}}}{d} \leq |z-1| \log \left(\frac{1}{1-1/q}\right) \leq \frac{r+1}{1-1/q}\leq 2(r+1).
    \end{equation*}
    If $r=O(1)$, we get a constant bound for \eqref{eqmulti}, and if $r$ grows, we obtain a bound of
    $\frac{\log q}{\log r}$. Therefore, in general, the following bound holds:
    \begin{equation}\label{sometailbound}
        \left|\sum_{d \geq X}\left( \frac{q^{d}u^{d}}{d+du^{d}(z-1)} - \frac{q^{d}u^{d}}{d}\right)\right| \ll \frac{\log q}{\log \bar{r}}.
    \end{equation}
  For the first summand on the right-hand side of \eqref{eq:triangle_bound}, the estimate \eqref{SCB}
  and Lemma~\ref{lem:basicbound} give
    \begin{align*}
   \left | \sum_{d \geq X}\frac{(\pi(d)-\tfrac{q^{d}}{d})u^{d}}{1+u^{d}(z-1)} \right|  \ll 
    \sum_{d\geq X}\frac{q^{d/2}}{d|\tfrac{1}{u^{d}}+z-1|} \ll \sum_{d\geq X}\frac{q^{d/2}\kappa ^{d} }{d}\leq \sum_{d\geq X}\frac{\tfrac{1}{q^{d/2}}}{d}\ll \frac{\log q}{\sqrt r \log r}.
    \end{align*}
    Here the last bound is for $r\geq 10$.
    Using Lemma~\ref{lem:basicbound} and a similar argument, we see that the sum is bounded for small
    $r$, and therefore
    \begin{equation}\label{secondtailbound}
\left | \sum_{d \geq X}\frac{(\pi(d)-\tfrac{q^{d}}{d})u^{d}}{1+u^{d}(z-1)} \right| \ll \frac{\log q}{\sqrt{\bar{r}}\log \bar{r}},
    \end{equation}
    for all $r>0$.
    Overall, from \eqref{sometailbound}, \eqref{secondtailbound}, and \eqref{smallDBound}, we get
    \begin{align}\label{lemma 2 simp 1}
    \sum_{d=1}^{\infty} \frac{\pi(d)u^{d}}{1+u^{d}(z-1)} = \sum_{d\geq X }\frac{q^{d}u^{d}}{d} +O\left(\frac{\log q}{\log \bar{r}}\right ).
    \end{align}
    We can write
    \begin{equation}\label{lemma 2 simp 2}
        \sum_{d\geq X}\frac{q^{d}u^{d}}{d}  =  \sum_{d\geq1} \frac{q^{d}u^{d}}{d}-\sum_{d< X}\frac{1}{d} + O \left(\sum_{d\leq X}\left|\frac{1-q^{d}u^{d}}{d}\right|\right ) .
    \end{equation}
    Using the complex mean value inequality with $F(x)=\frac{x^d}{d}$, we get
    \begin{align} \label{lemma 2 bound 1}
        \sum_{d\leq X}\left| \frac{1-q^{d}u^{d}}{d} \right| \leq  |1-qu|  \sum_{d\leq X}1\leq |1-qu|\cdot  \frac{\log \bar{r}}{\log q}.
    \end{align}
    
    Next, we want to prove that 
    \begin{equation} \label{harmonic sum}
        \sum_{d< X}\frac{1}{d} = (\log_{2}\bar{r} - \log_{2}q)+ \gamma  + O\left(\frac{\log q}{\log \bar{r}}\right).
    \end{equation}
    If $r\geq 10$, then $\bar{r}=r$. Therefore, \eqref{harmonic sum} is implied by the well-known result
\begin{equation*}
        \sum_{d\leq x}
        \frac{1}{d} = \log x + \gamma + O(1/x),\end{equation*}
        for $x>0$. 
        If $r<10$, then $\bar{r}=10$, and the left-hand side of \eqref{harmonic sum} is $O(1)$:
        \begin{equation*}
            \sum_{d< X}\frac{1}{d}\leq \sum_{d< \tfrac{\log 10}{\log q}}1 = O(1).
            \end{equation*}
        Hence, if $r<10$, then \eqref{harmonic sum} is equivalent to
        \begin{equation*}
            \log\log q +O(1) = O\left(\frac{\log q}{\log 10}
            \right ),
        \end{equation*}
        which is true. Using \eqref{lemma 2 simp 1}, \eqref{lemma 2 simp 2}, \eqref{lemma 2 bound 1},
        \eqref{harmonic sum}, and
\begin{equation*}
    \sum_{d\geq 1}\frac{q^{d}u^{d}}{d} = \log\left(\frac{1}{1-qu}\right),
    \end{equation*}
   we arrive at \eqref{eq:fz}.

        Similarly, using Lemma~\ref{lem:basicbound} and similar arguments, we arrive at
        \begin{align*}
            -f_{zz} &= \sum_{P\in\Irr}\left(\frac{u^{\deg P}}{1-u^{\deg P}+zu^{\deg P }} \right)^2 = \sum_{d=1}^{\infty}\pi(d)  \left(\frac{u^{d}}{1-u^{d}+zu^{d }} \right)^2 \\[0.75 em]
            &= \sum_{d<X}\pi(d)  \left(\frac{1}{\tfrac{1}{u^{d}}-1+z} \right)^2+\sum_{d\geq X}\pi(d)  \left(\frac{1}{\tfrac{1}{u^{d}}-1+z} \right)^2 \\[0.75 em]&= O\left(\sum_{d\geq X} \frac{q^{d}\kappa^{2d}}{d} + \frac{\log q}{\bar{r}\log\bar{r}}\right ) \\[0.75em]
            &=O\left(\frac{\log q}{\bar{r}\log \bar{r}}\right).
        \end{align*}
        This proves \eqref{eq:fzz}. By a direct computation of $f_{u}$, using \eqref{FCB} and
        $\frac{1}{1-u^{d}}\ll 1$, we get
        \begin{align} \label{3.0}
             &f_{u} = \sum_{d=1}^{\infty}\frac{du^{d-1}z \pi(d)}{(1-u^{d})(1-u^{d}+u^{d}z)}   =  z\sum_{d=1}^{\infty} \frac{du^{d-1}\pi(d)}{1-u^{d}} +  O\left  (r\sum_{d=1}^{\infty} \frac{|z-1|q^{d}\kappa ^{d-1}}{|\tfrac{1}{u^{d}}-1+z|}\right).
         \end{align}
         Treating the error term by estimating the contribution of small and large $d$, we obtain
         \begin{align*}
             \sum_{d=1}^{\infty}\frac{|z-1|q^{d}\kappa ^{d-1}}{|\tfrac{1}{u^{d}}-1+z|} \leq q\sum_{d< X}\frac{|z-1|}{|\tfrac{1}{u^{d}}-1+z|}+ q\sum_{d\geq X} \frac{|z-1|}{|\tfrac{1}{u^{d}}-1+z|}.
         \end{align*}
         From \eqref{2.1} it follows that
         \begin{equation} \label{3.1}
             \sum_{d<X}\frac{|z-1|}{|\tfrac{1}{u^{d}}-1+z|}\ll\frac{|z-1|}{\bar{r}} \frac{\log \bar{r}}{\log q},
         \end{equation}
         and from \eqref{2.2} it follows that 
         \begin{equation}\label{3.2}
             \sum_{d\geq X} \frac{|z-1|}{|\tfrac{1}{u^{d}}-1+z|}  \ll |z-1| \sum_{d\geq X}\frac{1}{q^d}\ll  \frac{|z-1|}{\bar{r}}.
         \end{equation}
         Combining \eqref{3.1}, \eqref{3.2}, and $|z-1| \ll \bar{r}$, we arrive at
        \begin{equation} \label{3.3}
            \sum_{d=1}^{\infty}\frac{|z-1|q^{d}\kappa^{d-1}}{|\tfrac{1}{u^{d}}-1+z|} \ll q\left(\frac{\log\bar{r}}{\log q}+1\right).
        \end{equation}
        From \eqref{3.0}, \eqref{3.1}, \eqref{3.2}, and \eqref{3.3}, it follows that
        \begin{equation}\label{3.7}
            f_{u}=z\sum_{d=1}^{\infty} \frac{du^{d-1}\pi(d)}{1-u^{d}} +O\left ( rq\left(\frac{  \log \bar{r}}{\log q}+1\right)\right) .
        \end{equation}
        We notice that the main term in \eqref{3.7} is related to the logarithmic derivative of zeta
        $\zeta_{q}(u) = \sum_{f\in \mathcal{M}}u^{\deg(f)}$. Namely,
        \begin{equation*}
            z\sum_{d=1}^{\infty}\frac{du^{d-1}\pi(d)}{1-u^{d}} = z \frac{\zeta_q'(u)}{\zeta_q(u)} = \frac{zq}{1-qu}.
        \end{equation*}
        This proves \eqref{eq:fu}.
        A direct computation gives
        \begin{align} \label{3.5}
           &f_{uu} = z\sum_{d=1}^{\infty} \frac{
d u^{d-2} \left( d-1 - u^d (z-2) + (d+1) u^{2d} (z-1) \right) 
}{
(1-u^{d})^2 \left(1 + u^d (z-1) \right)^2
} \cdot \pi(d).
        \end{align}
        We will show the main contribution comes from the $d-1$ term. For the $u^{d}(z-2)$ term, the
        estimates \eqref{FCB} and $|z-1|,|z-2|\ll \bar{r}$ imply:
        \begin{align*}   z\sum_{d=1}^{\infty}\frac{du^{d-2}u^{d}(z-2)\pi(d)}{(1-u^{d})^2(1+u^{d}(z-1))^2} &\ll r\bar{r}\sum_{d=1}^{\infty}\frac{\kappa^{2d-2}q^{d}}{|1-u^{d}|^2|1+u^{d}(z-1)|^2} \\&\ll r \bar{r} \sum_{d=1}^{\infty}\frac{q^{d}}{\kappa^2|\tfrac{1}{u^{d}}+z-1|^2}\\
        &\ll q^{2c}r \bar{r}\sum_{d=1}^{\infty}\frac{q^{d}}{|\tfrac{1}{u^{d}}+z-1|^2},
        \end{align*}
        where the last estimate follows from \(\kappa\geq q^{-c}\).
 If $r\leq q$, then $\bar{r}\ll q$. Hence, using \eqref{2.2}, we get
 \begin{equation*}
        q^{2c}r \bar{r}\sum_{d=1}^{\infty}\frac{q^{d}}{|\tfrac{1}{u^{d}}+z-1|^2} \ll \frac{q^{2c}}{q}r \bar r \ll q^{2c} r.
        \end{equation*}
        Otherwise, if $r>q$, then $r\asymp \bar{r}$, and we get
        \begin{equation*}          q^{2c}r\bar{r}\sum_{d=1}^{\infty}\frac{q^{d}}{|\tfrac{1}{u^{d}}+z-1|^2}\ll q^{2c}\sum_{d\leq X}q^{d}+q^{2c}r^2 \sum_{d\geq X}q^{d}\kappa^{2d}\ll q^{2c}r.
        \end{equation*}
    In a similar fashion, we treat the $(d+1)u^{2d}(z-1)$ term in \eqref{3.5}:
    \begin{align*}
        z\sum_{d=1}^{\infty}\frac{du^{d-2}(d+1)u^{2d}(z-1)\pi(d)}{(1-u^{d})^2(1+u^{d}(z-1))^2}&\ll \bar{r} r\sum_{d=1}^{\infty}\frac{d\kappa^{3d-2}q^{d}}{|1-u^{d}|^2|1+u^{d}(z-1)|^2}\\&\ll r \bar{r} \sum_{d=1}^{\infty}\frac{d}{\kappa^{2}|\tfrac{1}{u^{d}}+z-1|^2} \\[2pt]
       & \leq r \bar{r}q^{2c}\sum_{d=1}^{\infty} \frac{d}{|\tfrac{1}{u^{d}}+z-1|^2}.
    \end{align*}
    If $r>q$, then we analyze small/large $d$ separately: 
     \begin{align*}
       r \bar{r}q^{2c}\sum_{d=1}^{\infty} \frac{d}{|\tfrac{1}{u^{d}}+z-1|^2}  \ll 
         q^{2c}\sum_{d\leq X}d +q^{2c} \bar{r}^2\sum_{d\geq X}\frac{d}{q^{2d}}&\ll q^{2c} \left(\left(\frac{\log \bar{r}}{\log q}\right)^2+ \frac{\log \bar{r}}{\log q}\right)\\
         &\ll q^{2c} \left(\frac{\log \bar{r}}{\log q}\right)^2.
     \end{align*}
     Otherwise, if $r\leq q$, then $\bar{r}\ll q$, and the following bound holds:
     \begin{equation*}
          q^{2c}r \bar{r}\sum_{d=1}^{\infty} \frac{d}{|\tfrac{1}{u^{d}}+z-1|^2} \ll q^{2c}r \bar{r}\sum_{d=1}^{\infty}\frac{d}{q^{2d}}\ll \frac{q^{2c}}{q^2} r \bar{r}\ll q^{2c}\frac{r}{q}.
     \end{equation*}
 Combining the preceding estimates, we obtain
\begin{equation}\label{3.6}
    f_{uu}
    =
    z\sum_{d=1}^{\infty}
    \frac{d(d-1)u^{d-2}\pi(d)}
         {(1-u^d)^2\left(1+u^d(z-1)\right)^2}
    +O\left(q^{2c}r \left[ 1+\left(\frac{\log \bar{r}}{\log q }\right)^{2}\right]\right).
\end{equation}
Next, we compare the main term in \eqref{3.6} with
\begin{equation*}
    z\sum_{d=1}^{\infty}\pi(d)
    \frac{d(d-1)u^{d-2}(1-u^d)+d^2u^{2d-2}}
         {(1-u^d)^2}
    =
    z\frac{\partial}{\partial u}
    \left(\frac{\zeta_q'(u)}{\zeta_q(u)}\right)
    =
    \frac{zq^2}{(1-qu)^2}.
\end{equation*}

Define
\begin{align*}
\mathcal E
&:=
z\sum_{d=1}^{\infty}
\frac{d(d-1)u^{d-2}\pi(d)}
     {(1-u^d)^2\left(1+u^d(z-1)\right)^2}
-
z\frac{\partial}{\partial u}
\left(\frac{\zeta_q'(u)}{\zeta_q(u)}\right).
\end{align*}

By Lemma~\ref{lem:basicbound} and the same techniques we have been using, we obtain
\begin{align*}
|\mathcal E|
&=
\left|
\begin{aligned}
&z\sum_{d=1}^{\infty}
\frac{u^{d-2}\pi(d)}
     {(1-u^d)^2\left(1+u^d(z-1)\right)^2}
\\
&\qquad{}\times
\Bigl(
    d u^d\bigl(1+2(d-1)(z-1)\bigr)
    +2d u^{2d}(z-1)
\\
&\hspace{7em}{}
    +d(d-1)u^{2d}(z-1)^2
    +d u^{3d}(z-1)^2
\Bigr)
\end{aligned}
\right|
\\[0.5 em]
&\ll
r\bar r
\sum_{d=1}^{\infty}
\frac{d \kappa^{2d-2}q^d}
     {\left|1+u^d(z-1)\right|^2}
+
r\bar r
\sum_{d=1}^{\infty}
\frac{\kappa^{3d-2}q^d}
     {\left|1+u^d(z-1)\right|^2}
\\[0.5 em]
&\quad+
r\bar r^2
\sum_{d=1}^{\infty}
\frac{d \kappa^{3d-2}q^d}
     {\left|1+u^d(z-1)\right|^2}
+
r\bar r^2
\sum_{d=1}^{\infty}
\frac{\kappa^{4d-2}q^d}
     {\left|1+u^d(z-1)\right|^2}.\\[0.5 em]
     &\ll rq^{2c} \left [ \left(\frac{\log \bar{r}}{\log q}\right)^2  +1\right ].
\end{align*}
By combining the error term in \eqref{3.6} and the bound on $|\mathcal E|$, we get \eqref{eq:fuu}.
By direct computation of the derivative, we obtain
\begin{align*}
    f_{zu}
    &=\sum_{d\ge1}\frac{d\pi(d)u^{d-1}}{(1+u^d(z-1))^2}\\
    &=\frac{q}{1-qu}+O\!\left(
      \sum_{d\ge1}\left|
      \frac{d\pi(d)u^{2d-1}(-(2z-1)-u^d(z-1)^2)}
           {(1+u^d(z-1))^2(1-u^d)}\right|\right).
\end{align*}
Using similar arguments, we obtain
\begin{align*}
    &\sum_{d\ge1}\left|
      \frac{d\pi(d)u^{2d-1}(-(2z-1)-u^d(z-1)^2)}
           {(1+u^d(z-1))^2(1-u^d)}\right|\\
    &\qquad\ll\sum_{d\ge1}\left|
      \frac{q^du^{2d-1}(-(2z-1)-u^d(z-1)^2)}
           {(1+u^d(z-1))^2}\right|\\
    &\qquad\ll\bar r\sum_{d\ge1}
      \frac{q^d\kappa^{2d-1}}{|1+u^d(z-1)|^2}
      +\bar r^2\sum_{d\ge1}
      \frac{q^d\kappa^{3d-1}}{|1+u^d(z-1)|^2}.
\end{align*}
     For the first summand, we have
     \begin{align*}
\bar{r}\sum_{d=1}^{\infty}\left|
\frac{q^d \, u^{2d - 1} }{(1 + u^d(z - 1))^2 }\right| =\bar{r}\sum_{d=1}^{\infty}\left|
\frac{q^d \,  }{u(\tfrac{1}{u^{d}} + z - 1)^2 }\right| &\leq \bar{r}q^{c}\sum_{d=1}^{\infty}
\frac{q^d \,  }{|\tfrac{1}{u^{d}} + z - 1|^2 }\\[0.5 em] 
&\ll \frac{q^{c}}{\bar{r}} \sum_{d\leq X}q^{d}+ \bar{r}q^{c}\sum_{d\geq X} \frac{1}{q^d}\ll q^{c}.
     \end{align*}
     For the second summand, we have
     \begin{equation*}
         \bar{r}^2\sum_{d=1}^{\infty}\left|
\frac{q^d \, u^{3d - 1} }{(1 + u^d(z - 1))^2 }\right| \leq  \bar{r}^2q^{c}\sum_{d=1}^{\infty}\frac{1}{|\tfrac{1}{u^{d}}+z-1|^2} \ll q^{c}\left(\frac{\log \bar{r}}{\log q}+1 \right) .
     \end{equation*}
     This proves \eqref{eq:fzu} as required. 
\end{proof}

Having obtained the necessary estimates for the derivatives of $f(z,u)$, we establish the existence
and uniqueness of the saddle point.
\begin{lemma}\label{lem:eq_existence}
For fixed $q$, let $n,k$ be real with $n\ge 2$ and
$2\le k\le C_q\,n/\log n$ for a sufficiently small constant $C_q>0$ depending only on $q$. Then the
system of equations \eqref{equations} has a unique solution $(\rho , \alpha )$ with $\rho>0$ and
$1/q^{2}<\alpha<1/q$. This solution depends smoothly on $(k,n)$. If, in addition, $k\le n/(\log n)^2$, then
\begin{equation*}
    1-\alpha q = \frac{\rho}{n} \left(1+O\left(\frac{\rho \log \bar{\rho }}{n}\right) \right),
\end{equation*}
where $\rho$ satisfies
\begin{equation*}
    \rho = \frac{k}{M} \left(1+O(R) \right) = \frac{k}{L} \left(1+O\left(\frac{\log L}{L } \right) \right), 
\end{equation*}
and if $10 \log n \leq  k \leq (\log n)^{A}$ for some constant $A>0$, then with
$\Delta:=\frac{\log(y\log\bar y/C)}{\log n}$ we have
\begin{equation}\label{rho acurate approx}
    \rho = \frac{y}{1- \Delta } \left(1+O_A\left(\frac{\log_{2}n}{(\log n)^2}+ \frac{1}{ \log n \log \bar y} \right)  \right). 
\end{equation}
\end{lemma}
\begin{proof}
The second equation in \eqref{equations} is
\begin{equation*}
        f_{u}=\sum_{d=1}^{\infty}\frac{d\kappa^{d-1}r \pi(d)}{(1-\kappa^{d})(1-\kappa^{d}+\kappa^{d}r)}  = \frac{n}{\kappa} .
    \end{equation*}
    The summands of $f_u$ are positive. Moreover, since their
derivatives with respect to $r$, namely the corresponding summands
of $f_{zu}$, are positive for every $(\kappa,r)$, the
summands of $f_u$ are strictly increasing in $r$. Since the series defining
$f_u$ converges for every fixed finite $r$, the decreasing form of
the monotone convergence theorem applies as $r\to0^+$, while the
usual form applies as $r\to\infty$. Therefore,
\begin{align*}
\lim_{r\to0^+}
\sum_{d=1}^{\infty}
\frac{d\kappa^{d-1}r\pi(d)}
{(1-\kappa^{d})(1-\kappa^{d}+\kappa^{d}r)}
&=0,\\
\lim_{r\to\infty}
\sum_{d=1}^{\infty}
\frac{d\kappa^{d-1}r\pi(d)}
{(1-\kappa^{d})(1-\kappa^{d}+\kappa^{d}r)}
&=
\sum_{d=1}^{\infty}
\frac{d\pi(d)}{\kappa(1-\kappa^{d})}
=\infty.
\end{align*}
     Since $f_{u}$ is continuous and strictly increasing, with $\lim_{r \to 0^{+}}f_{u} = 0$ and
     $\lim_{r\to \infty}f_{u} = \infty$, for every $\kappa$ there exists a unique $r(\kappa)$ such that
     \begin{equation}
         \kappa f_{u}=\sum_{d=1}^{\infty}\frac{d\kappa^{d}r(\kappa) \pi(d)}{(1-\kappa^{d})(1-\kappa^{d}+\kappa^{d}r(\kappa))}  = n .\label{eq:n_eq}
     \end{equation}
     Define
     \begin{equation}
         h(\kappa) \coloneqq\sum_{d=1}^{\infty}\frac{\ r(\kappa)\pi(d)\kappa^{{d}}}{1-\kappa^{d}+r(\kappa)\kappa^{d}} .  \label{eq:h_def}
     \end{equation}
     We want to show that there exists a unique $\frac{1}{q^{2}}<\alpha<\frac{1}{q}$ such that $h(\alpha)=k$. To that end, we start by proving  \begin{equation*}
          \lim_{\kappa\to \tfrac{1}{q}-}h(\kappa) = 0.
     \end{equation*}
     Notice that $h(\kappa) = r(\kappa)f_{z}$, and the behavior of $f_{z}$ is more or less understood.
     What we do not quite understand is the behavior of $r(\kappa)$. Additionally, we know that
     $\kappa f_u(r(\kappa),\kappa)=n$, and we have a good understanding of $f_{u}$. This will allow us to
     extract an approximation of $r(\kappa)$.

     Put $D= \frac{\log r}{ \log 1/\kappa}$. If $r>1/\kappa$, then $\log r>0$ and
     $\tfrac{\log r}{\log \tfrac{1}{\kappa}} \leq \tfrac{\log r} {\log q}$. Hence,
     Lemma~\ref{lem:basicbound} applies, and we obtain
     \begin{align}\label{fDdir}
        \sum_{d=1}^{\infty}\frac{d\kappa^dr\pi(d)}{(1-\kappa^d)(1-\kappa^d+\kappa^dr)} \ll \sum_{d\leq D}d\pi(d)+r\sum_{d> D}d\kappa^d\pi(d).
    \end{align}
    This also holds if $r<1/\kappa$, with the first sum empty. This establishes the bound in the first
    direction. To establish the bound in the other direction, we treat two cases.
    If $r<1/\kappa$, then the range $1\leq d \leq D$ is empty and we get
    \begin{equation}\label{sDir1}
        \sum_{d=1}^{\infty}\frac{d\kappa^dr\pi(d)}{(1-\kappa^d)(1-\kappa^d+\kappa^dr)}\gg r\sum_{d=1}^{\infty}d\kappa^d\pi(d).
    \end{equation}
    Otherwise, if $r\geq 1/\kappa$, then we get
   \begin{equation}\label{sDir2}
    \begin{split}
        \sum_{d=1}^{\infty}\frac{d\kappa^dr\pi(d)}{(1-\kappa^d)(1-\kappa^d+\kappa^dr)}  &\geq \sum_{d\leq D}\frac{d\kappa^dr\pi(d)}{1-\kappa^d+\kappa^dr}+\sum_{d> D}\frac{d\kappa^dr\pi(d)}{1-\kappa^d+\kappa^dr} \\
        &\gg \sum_{d\leq D} d \pi(d)+r \sum_{d> D}d \kappa^d \pi(d).
    \end{split}
\end{equation}
    From \eqref{fDdir}, \eqref{sDir1}, and \eqref{sDir2}, it follows that
    \begin{equation}
        n=\sum_{d=1}^{\infty}\frac{d\kappa^dr\pi(d)}{(1-\kappa^d)(1-\kappa^d+\kappa^dr)} \asymp \sum_{d\leq D}d\pi(d)+r\sum_{d> D}d\kappa^d\pi(d).
        \label{eq:fu_asym}
    \end{equation} 
    Using similar arguments, we obtain
    \begin{equation}
        h(\kappa)=\sum_{d=1}^{\infty}\frac{\ \kappa^{{d}}r\pi(d)}{1-\kappa^{d}+r(\kappa)\kappa^{d}}\asymp \sum_{d\leq D}\pi(d)+r\sum_{d> D}\kappa^d\pi(d).
        \label{eq:h_asym}
    \end{equation}
   If $r\geq 1/\kappa$, then, using \eqref{eq:fu_asym}, we get
   \begin{equation}
       n \asymp \sum_{d\leq D}d\pi(d)+ r \ \sum _{d> D} \kappa^d q^d  \asymp \frac{r^{\tfrac{\log q}{\log 1/\kappa}}}{1-\kappa q}.\label{4.1}
   \end{equation}
  If $r<1/\kappa$, then, by estimating the second sum, we arrive at
  \begin{equation*}
      n \asymp r\sum_{d=1}^{\infty}\kappa^{d}q^{d} \asymp \frac{r}{1-\kappa q }.
  \end{equation*}
  Overall, we have
\[
r(\kappa)^{\frac{\log q}{\log(1/\kappa)}}\asymp n(1-\kappa q),
\]
if \(r(\kappa)\geq1/\kappa\), and
\[
r(\kappa)\asymp n(1-\kappa q),
\]
if \(r(\kappa)<1/\kappa\). Suppose that \(r(\kappa)<1/\kappa\). Then
\[
1-\kappa q\leq n(1-\kappa q)\ll q^2.
\]
If \(1-\kappa q\) is bounded away from zero, then \(n(1-\kappa q)\) is bounded above and below. Since
\[
\frac{\log q}{\log(1/\kappa)}\asymp1,
\]
we obtain
\[
\bigl(n(1-\kappa q)\bigr)^{\frac{\log q}{\log(1/\kappa)}}
\asymp n(1-\kappa q).
\]
It remains to consider \(\kappa\) sufficiently close to \(1/q\). In this case,
\[
\left|\frac{\log q}{\log(1/\kappa)}-1\right|
\ll 1-\kappa q,
\]
and therefore
\[
\left|
\left(\frac{\log q}{\log(1/\kappa)}-1\right)
\log\bigl(n(1-\kappa q)\bigr)
\right|
\ll
(1-\kappa q)\left|\log(1-\kappa q)\right|
\longrightarrow0.
\]
Consequently,
\[
\bigl(n(1-\kappa q)\bigr)^{\frac{\log q}{\log(1/\kappa)}}
\sim n(1-\kappa q).
\]
Since \(r(\kappa)\asymp n(1-\kappa q)\), we conclude that
\begin{equation}
r(\kappa)^{\frac{\log q}{\log(1/\kappa)}}
\asymp n(1-\kappa q),
\label{eq:r_asymp}
\end{equation}
uniformly for \(q^{-2}\leq\kappa<q^{-1}\).
 By \eqref{eq:r_asymp} and \eqref{eq:h_def}, we arrive at
    \begin{equation*}
        h(\kappa)= r(\kappa)\sum_{d=1}^{\infty}\frac{\pi(d)\kappa^{{d}}}{1-\kappa^{d}+r(\kappa)\kappa^{d}}\ll r(\kappa)\sum_{d=1}^{\infty}\frac{q^d\kappa^d}{d}\ll r(\kappa)\log\left(\frac{1}{1-\kappa q}\right)\xrightarrow[\kappa \to 1/q]{} 0.
    \end{equation*}
    Next, we find a lower bound for $h(\kappa)$. Let $0<\eta'<\log 2$, and assume
    \begin{equation}
        \kappa<q^{-(1+\eta'/\log n)} \label{eq:kappa_bound} , 
    \end{equation}
    and set
    \begin{equation}
        z=\max\left(\frac{\log n}{\log q}+1,\frac{\log r}{\log 1/\kappa},3\right) .\label{eq:z_def}
    \end{equation}
    For such values, we have
    \begin{equation*}
        \sum_{d>z} \kappa^dq^d = \frac{(\kappa q)^{\lfloor z \rfloor+1}}{1-\kappa q}, 
         \quad \quad \sum_{z<d\leq 2z} \kappa^dq^d = \frac{(\kappa q)^{\lfloor z \rfloor +1}}{1-\kappa q} -\frac{(\kappa q)^{\lfloor 2z \rfloor +1}}{1-\kappa q}.
    \end{equation*}
    We want to show that, assuming \eqref{eq:kappa_bound} and \eqref{eq:z_def}, we have
    \begin{equation}\label{eq:trucate}
        \sum_{z<d\leq 2z} \kappa^dq^d \gg \sum_{d>z}\kappa^d q^d.
    \end{equation}
Consider the ratio
\begin{equation*}
    \left| \frac{  \sum
_{z<d\leq 2z} \kappa^dq^d }{\sum_{d>z}\kappa^d q^d }\right| = 1- (\kappa q)^{\lfloor2z \rfloor - \lfloor z\rfloor}\geq 1-(\kappa q)^{z-1}.
\end{equation*}
 By \eqref{eq:kappa_bound} and \eqref{eq:z_def}, we obtain
\begin{equation*}
    (\kappa q)^{z-1} =e^{-(z-1)(\log(1/\kappa)- \log q)  } \leq e^{-(z-1)(\frac{\eta'}{\log n}) \log q} \leq e^{-\eta'}.
\end{equation*}
Therefore,
\begin{equation*}
     \left| \frac{  \sum
_{z<d\leq 2z} \kappa^dq^d }{\sum_{d>z}\kappa^d q^d }\right|\geq  1-e^{- \eta ' }.
\end{equation*}
This proves \eqref{eq:trucate}. Next, we want to show
\begin{equation}
    z\ll  \log n.
    \label{eq:z_bound}
\end{equation}
If $z = \frac{\log n}{\log q}+1$ or $z=3$, the bound follows immediately from $n\geq2$. Otherwise,
\[
    z=\frac{\log r}{\log(1/\kappa)}>\frac{\log n}{\log q}+1.
\]
Since $\log(1/\kappa)>\log q$, this implies $\log r>\log n$, and hence $r>n\geq2$.
Put
\[
    a=\frac{\log(1/\kappa)}{\log q}.
\]
The bounds on $\kappa$ give $1<a\le2$. By \eqref{eq:r_asymp},
\[
    r^{1/a}\asymp n(1-\kappa q)\leq n,
\]
and therefore $r\ll n^a\leq n^2$. Taking logarithms gives
\[
    \log n<\log r\leq2\log n+O(1)\ll\log n,
\]
where the last estimate holds for every $n\geq2$. Thus $\log r\asymp\log n$ in this case, and
$z=\log r/\log(1/\kappa)\ll\log n$.
This proves \eqref{eq:z_bound}. Using \eqref{eq:n_eq}, \eqref{eq:h_def}, \eqref{eq:fu_asym},
\eqref{eq:trucate}, and \eqref{eq:z_bound}, we obtain
\begin{align*}
   n = \sum_{d=1}^{\infty}\frac{d\kappa^dr\pi(d)}{(1-\kappa^d)(1-\kappa^d+\kappa^dr)} \asymp \sum_{d\leq 2z}\frac{d\kappa^dr\pi(d)}{(1-\kappa^d)(1-\kappa^d+\kappa^dr)} &\ll z \sum_{d=1}^{\infty}\frac{\kappa^dr\pi(d)}{1-\kappa^d+\kappa^dr}\\ 
   &= zh(\kappa) \ll \log n \cdot  h(\kappa).
\end{align*}
Therefore, we conclude that
\begin{equation*}
    h(\kappa)\gg n/\log n,
\end{equation*}
    for $q^{-2}\le\kappa < q^{-(1+\eta'/\log n)}$, where the implied constant depends only on $q$ and
    $\eta'$; recall that \eqref{eq:r_asymp} holds uniformly on $q^{-2}\le\kappa<q^{-1}$. So far, every
    fixed $0<\eta'<\log 2$ would have worked. Now choose $\eta'$ sufficiently small for the monotonicity
    argument and the estimates below. These requirements depend only on $q$, not on $C_0$ or $C_q$. For
    this fixed choice of $\eta'$, let $C_0=C_0(q,\eta')>0$ be the constant in the preceding lower bound,
    and choose $0<C_q\le C_0/2$. Since $k\le C_q\,n/\log n$, we get
\begin{equation}\label{eq:h_gt_k}
    h(\kappa)\ge C_0\,\frac{n}{\log n}>k\qquad\text{for } q^{-2}\le\kappa < q^{-(1+\eta'/\log n)};
\end{equation}
    in particular $h(q^{-2})>k$. Next, for sufficiently small $\eta'$, we show that
$h$ has negative derivative on the interval
\[
    [q^{-(1+\eta'/\log n)},1/q).
\]
By \eqref{equations} and the definition of $r(\kappa)$, we have
\begin{equation}\label{kfu=n}
    \kappa f_{u}(r(\kappa), \kappa) = n.
\end{equation}
By the implicit function theorem, $r(\kappa)$, and hence $h(\kappa)=r(\kappa)f_z(r(\kappa),\kappa)$,
is continuously differentiable.
By differentiating both sides with respect to $\kappa$, we get
\begin{equation}
    r'(\kappa) = -\left( \frac{f_{uu}}{f_{zu}}+\frac{f_{u}}{\kappa f_{zu}} \right). \label{eq:rTag}
\end{equation}
We apply the estimates of Lemma~\ref{lem:diffbounds} to each summand:
\begin{align*}
    &\frac{f_{uu}}{f_{zu}}= \frac{ \frac{rq^2}{(1-q\kappa)^2}+O(r(\log \bar{r})^2)}{\frac{q}{1-q\kappa}+O\left(\log \bar{r} \right)} =\frac{rq}{1-q\kappa}\left(\frac{1+O((\log \bar{r})^2(1-q\kappa)^2)}{1+O((\log \bar{r})(1-q\kappa))} \right).
\end{align*}
Since $\kappa \in [q^{-(1+\eta'/\log n )},1/q)$, we have
\begin{equation*}
    (1-\kappa q) \leq 1-q^{-\eta'/\log n } = 1-e^{-(\eta' / \log n)\log q} \leq (\eta' / \log n)\log q,
\end{equation*}
and, by \eqref{eq:r_asymp},
\begin{equation*}
    \log \bar{r} \ll  \log n.
\end{equation*}
Substituting these bounds, we get
\begin{equation}
\begin{aligned}
\frac{1+O\!\left((\log\bar r)^2(1-q\kappa)^2\right)}{1+O\!\left((\log\bar r)(1-q\kappa)\right)}
= \frac{1+O(\eta'^2)}{1+O(\eta')}
= 1+O(\eta'),
\end{aligned}
\label{eq:fTerm_rTag}
\end{equation}
where, in the last equality, we used $\eta'<1$. Overall, we obtain
\begin{equation*}
    \frac{f_{uu}}{f_{zu}} = \frac{rq}{1-q\kappa}(1+O(\eta')).
\end{equation*}
In a similar fashion, we estimate the second summand of \eqref{eq:rTag}:
\begin{equation}
    \frac{f_{u}}{\kappa f_{zu}} =\frac{\frac{rq}{1-q\kappa}+O(r\log \bar{r})}{\frac{q\kappa}{1-q\kappa}+O(\log \bar{r})} = \frac{r}{\kappa}\left(\frac{1+O(\log \bar{r}(1-q\kappa))}{1+O(\log \bar{r}(1-q\kappa))} \right) = \frac{r}{\kappa}\left(1+O(\eta')\right ). \label{eq:sTerm_rTag}
\end{equation}
From \eqref{eq:rTag}, \eqref{eq:fTerm_rTag}, and \eqref{eq:sTerm_rTag}, we get
\begin{equation}
    r'(\kappa) =- \frac{r(\kappa)}{\kappa(1-q\kappa)}\left(1+O(\eta') \right) .\label{eq:asymp_rTag}
\end{equation}
By definition, we have $h(\kappa) =r(\kappa)f_{z}(r(\kappa),\kappa)$; therefore,
\begin{equation*}
    h'(\kappa) = r'(f_{z}+r\cdot f_{zz})+r\cdot f_{zu}.
\end{equation*}
By \eqref{eq:asymp_rTag},
\begin{equation}
    h'(\kappa) = -\frac{r}{\kappa(1-q\kappa)}\left((1+O(\eta'))(f_{z}+r\cdot f_{zz})-\kappa (1-q\kappa)f_{zu}\right) .\label{eq:hTag_expanded}
\end{equation}
By Lemma~\ref{lem:diffbounds},
\begin{equation*}
    f_{z} = \log \left(  \frac{\log q}{(1-q\kappa)\log \bar{r}}\right)+O(1) +O\left  ((1-q\kappa)\left( \frac{\log \bar{r}}{\log q}\right)\right)=\log \left(  \frac{\log q}{(1-q\kappa)\log \bar{r}}\right)+O(1),
\end{equation*}
where, in the last equality, we used
\begin{equation*}
    (1-q\kappa)\left(\frac{\log \bar{r}}{\log q}\right) \ll \eta ' \ll 1.
\end{equation*}
By Lemma~\ref{lem:diffbounds},
 \begin{equation*}
     rf_{zz} \ll  \frac{1}{\log \bar{r}} \ll 1,
 \end{equation*}
 and
 \begin{equation*}
     \kappa(1-q\kappa)f_{zu} = \kappa q+O(\eta ') \ll 1.
 \end{equation*}
 We conclude that
 \begin{align*}
    &-h'(\kappa) = \frac{r}{\kappa(1-q\kappa)}\left((1+O(\eta'))(\log \left(  \frac{\log q}{(1-q\kappa)\log \bar{r}}\right)+O(1))+O(1)\right)\\[5pt]
    &\geq  \frac{r}{\kappa(1-q\kappa)}\left(\log\left(\frac{\log q}{\eta '}  \right)+O(1)\right)>0,
\end{align*}
 for sufficiently small $\eta'$. Therefore, $h(\kappa)$ is decreasing in
 $[q^{-(1+\eta'/\log n )},1/q)$ for sufficiently small $\eta'$.

Finally, by \eqref{eq:h_gt_k}, $h(q^{-2})>k$ and $h>k$ on $[q^{-2},q^{-(1+\eta'/\log n)})$, while
$h(\kappa)\to0<k$ as $\kappa\to1/q^-$. By the intermediate value theorem there is
$\alpha\in(q^{-2},1/q)$ with $h(\alpha)=k$, and necessarily $\alpha\ge q^{-(1+\eta'/\log n)}$ by
\eqref{eq:h_gt_k}. Since $h$ is strictly decreasing on $[q^{-(1+\eta'/\log n)},1/q)$, this $\alpha$
is unique. Setting $\rho\coloneqq r(\alpha)$ gives the unique solution $(\rho,\alpha)$ of
\eqref{equations}.

At fixed $n$, differentiating $\kappa f_u(r(\kappa),\kappa)=n$ and
$h(\kappa)=r(\kappa)f_z(r(\kappa),\kappa)$ gives the Jacobian determinant
\[
    \left.\frac{\partial(r f_z,\,\kappa f_u)}{\partial(r,\kappa)}\right|_{(\rho,\alpha)}
    =-\alpha f_{zu}(\rho,\alpha)\,h'(\alpha)>0,
\]
since $f_{zu}(\rho,\alpha)>0$ and $h'(\alpha)<0$. As $f$ is real analytic near the saddle,
the implicit function theorem gives a smooth local solution in $(k,n)$. By uniqueness these
local solutions agree on overlaps in the stated range.

By \eqref{equations} and Lemma~\ref{lem:diffbounds},
\begin{equation*}
    n=\alpha f_u(\rho,\alpha)
    =\frac{\alpha\rho q}{1-q\alpha}+O(\alpha\rho\log\bar\rho).
\end{equation*}
The bound $\alpha\ge q^{-(1+\eta'/\log n)}$ gives
$1-q\alpha\ll\eta'/\log n$. Since $\log\bar\rho\ll\log n$,
\begin{equation*}
    n=\frac{\alpha\rho q}{1-q\alpha}
      \left(1+O\bigl((1-q\alpha)\log\bar\rho\bigr)\right),
    \qquad (1-q\alpha)\log\bar\rho\ll\eta'.
\end{equation*}
For our fixed, sufficiently small $\eta'$, this implies
$1-q\alpha\asymp\rho/n$, and hence
$(1-q\alpha)\log\bar\rho\asymp\rho\log\bar\rho/n$. Thus
\begin{equation*}
    \frac1\alpha-q
    =\frac{\rho q}{n}
      \left(1+O\left(\frac{\rho\log\bar\rho}{n}\right)\right),
\end{equation*}
so
\begin{equation*}
    \frac1\alpha=q+\frac{\rho q}{n}
        +O\left(\frac{\rho^2\log\bar\rho}{n^2}\right).
\end{equation*}
Both $1/\alpha$ and $q(1+\rho/n)$ are at least $q$. Taking reciprocals therefore gives
\begin{equation*}
    \alpha=\frac{1}{q(1+\rho/n)}
        +O\left(\frac{\rho^2\log\bar\rho}{n^2}\right)
    =\frac1q\left(1-\frac\rho n\right)
        +O\left(\frac{\rho^2\log\bar\rho}{n^2}\right),
\end{equation*}
and therefore
\begin{equation}
\label{eq:alpha_asymp}
    1-\alpha q =\frac{\rho}{n}\left(1+O\left(\frac{\rho\log \bar{\rho}}{n}\right)\right).
\end{equation}
Next, we try to understand $\rho$. From the definition of $(\rho,\alpha)$ as a solution to
\eqref{equations} and by \eqref{eq:alpha_asymp}, we get
\begin{align}
    &\frac{k}{\rho} = f_{z}(\rho,\alpha)= \log\left( \frac{1}{1-q\alpha}\right)+ \log_{2}q- \log_{2}\bar{\rho}- \gamma + O \left(\frac{1}{\log \bar{\rho}}+|1-q \alpha|\log \bar{\rho} \right)\\[0.5 em]
    & \label{eq:k/rho}= \log \left(\frac{n}{\rho\log \bar{\rho}}\right) + c_{3}+O\left(\frac{1}{\log \bar{\rho}} +\frac{\rho \log \bar{\rho}}{n}\right),
\end{align}
where $c_3=\log_2 q-\gamma$.
To justify the approximation $k/\rho \approx \log \left( \frac{n}{\rho \log \bar{\rho}}\right)$, we
show that $n/(\rho\log\bar{\rho })$ can be made as large as needed by the initial choice of $\eta'$.
Using \eqref{eq:r_asymp} and $1-\alpha q \ll \frac{\eta'}{\log n}$, we get
\begin{equation} \label{ge1/eta}
   \frac{n}{ \rho \log \bar{\rho}} \gg \frac{n}{(n(1-\alpha q))^{\frac{\log1/\alpha}{\log q}}\log(n)}  \gg \left(\frac{\log n}{n} \right)^{\frac{\log \frac{1}{\alpha}-\log q}{\log q}}\frac{1}{\eta'}.
\end{equation}
Since $\frac{\log n}{n} \leq 1$ and $\frac{\log \frac{1}{\alpha}-\log q}{\log q} \ll \eta'/\log n$, we get
\begin{equation*}
    \frac{n}{\rho \log \bar{\rho}} \gg 1/\eta'.
\end{equation*}
A direct calculation shows that the implicit constant does not depend on $\eta'$. By choosing
$\eta'$ sufficiently small before fixing $C_0$ and $C_q$, the lower bound for $n/(\rho\log\bar\rho)$
is as large as needed. The following heuristic calculation motivates the next step. Currently, we
have two problems with \eqref{eq:k/rho}: first, $\rho$ appears in the main term on both sides, and
second, $\rho$ also appears in the error term. When $k$ is at most a fixed power of $\log n$,
the saddle equation suggests that
\begin{equation*}
    \frac{k}{\rho} \approx \log\left( \frac{n}{\rho \log \bar{\rho }}\right) \approx\log n \implies \rho  \approx k/\log n.
\end{equation*}
On this scale, $\log k-\log\rho$ is only about $\log\log n$. This suggests replacing $\rho$ by $k$
inside the logarithm. We estimate the resulting error below for the full range of $k$.
\begin{equation*}
   \log \left(\frac{n}{\rho \log \bar{\rho }}\right ) \approx \log \left(\frac{n}{k \log \bar{k }}\right ) \approx \log\left( \frac{n}{k\log(k+1)}\right).
\end{equation*}
The previous discussion motivates the following estimate:
\begin{equation*}
    \left|\log\left( \frac{n}{\rho\log
    \bar{\rho}}\right)-\log\left( \frac{n}{k\log(k+1)}\right) \right| =\left| \log\left( \frac{k \log(k+1)}{\rho \log \bar{\rho}}\right)\right|.
\end{equation*}
Also,
\begin{equation*}
    \frac{1}{\log \bar{\rho}}+\frac{\rho \log \bar{\rho}}{n} \ll 1.
\end{equation*}
Therefore,
\begin{equation*}
    \frac{k}{\rho} = \log \left(\frac{n}{k\log(k+1)} \right)+O\left(1+ \log\left( \frac{k\log(k+1)}{\rho \log \bar{\rho }} \right)\right).
\end{equation*}
In the last step we used $\frac{k}{\rho}\gg\log(1/\eta')$, which follows from \eqref{eq:k/rho} and
\eqref{ge1/eta}. For sufficiently small $\eta'$, this ensures that
$\log\left( \frac{k\log(k+1)}{\rho \log \bar{\rho }} \right)$ is positive.
Denote
\begin{equation*}
    L \coloneqq\log \left(\frac{n}{k\log(k+1)} \right).
\end{equation*}
In this notation, we have
\begin{equation}
    k/\rho = L+O(1+ \log(k/\rho)), \label{eqq:k/rho 2}
\end{equation}
where we used
\begin{align*}
    \log\left(\frac{k\log(k+1)}{\rho \log \bar{\rho}}\right) &= \log(k/\rho)+\log\left(\frac{\log(k+1)}{\log\bar{\rho}}\right)\\[0.7em]
    &\asymp\log(k/\rho)+ \log\left( 1+ \frac{\log (k/\bar{\rho})}{\log \bar{\rho}}\right)\ll \log (k/\rho).
\end{align*}
Since $k/\rho$ is large, \eqref{eqq:k/rho 2} implies $k/\rho \asymp L$, and therefore
\begin{equation*}
    \rho \asymp\frac{k}{L}.
\end{equation*}
Substituting this into \eqref{eq:k/rho}, we get
\begin{equation*}
    \frac{k}{\rho} = \log\left(\frac{n}{y_{1}\log \bar{y_{1}}}\right)+O(1)  = \log\xi +O(1),
\end{equation*}
where
\begin{equation*}
    y_{1} \coloneqq k/L  \quad \text{and} \quad \xi\coloneqq \frac{n}{y_{1}\log ( y_{1}+2) }.
\end{equation*}
Using
\begin{equation*}
    \log \xi = L+O(\log L ),
\end{equation*}
we obtain
\begin{equation}\label{eq:n/rho}
    \frac{n}{\rho} = \frac{n}{k}\log \xi \left(1+O\left( \frac{1}{\log \xi}\right) \right)= \frac{n}{k}\log \xi \left(1+O\left( \frac{1}{L}\right) \right).
\end{equation}
Also, from $\rho \asymp y_{1}$, we get
\begin{equation}  \label{eq:loglogrho}
     \log_{2}\bar{\rho} = \log_{2}\bar{y_{1}}+O\left(\frac{1}{\log \bar{y_{1}}}\right).
\end{equation} 
Inserting \eqref{eq:n/rho} and \eqref{eq:loglogrho} into \eqref{eq:k/rho} and using
$\frac{\rho \log \bar{\rho}}{n}\ll 1/L$, we get
\begin{equation*}
    \frac{k}{\rho} = \log \left(\frac{\xi \log \xi}{L} \right)+c_{3}+O\left(\frac{1}{L}+\frac{1}{\log\bar{y_{1}}} \right).
\end{equation*}
We now use the stronger hypothesis $k\le n/(\log n)^2$ to make the relative
error tend to zero uniformly when we invert this estimate for $k/\rho$.
For sufficiently large $n$, we have $k+1\le n$, so the hypothesis gives
\[
    k\log(k+1)\le \frac{n}{\log n},
    \qquad L=\log\left(\frac{n}{k\log(k+1)}\right)\ge \log\log n.
\]
Put $C=\exp(c_3)$ and $M=\log(C\xi\log\xi/L)$. Since $\log\xi=L+O(\log L)$,
\begin{equation}\label{eq:M}
    M=\log\xi+\log\left(C\frac{\log\xi}{L}\right)=L+O(\log L).
\end{equation}
Thus $M\sim L\to\infty$ uniformly. Dividing the error in $k/\rho$ by $M$
gives $O(R)=o(1)$, so taking reciprocals yields
     \begin{equation} \label{eq:rho}
         \rho = \frac{k}{M}\left(1+O(R) \right),
     \end{equation}
     where
     \begin{equation*}
         R \coloneqq \frac{1}{L^2}+\frac{1}{L\log (y_{1}+2)}.
\end{equation*}
     To get the second, less precise estimate, we insert \eqref{eq:M} into \eqref{eq:rho} and get
     \begin{equation*}
         \rho = \frac{k}{L}\left(1+O\left(\frac{\log L}{L}\right)\right).
     \end{equation*}
     If $2\leq k\leq (\log n)^A$ for fixed $A>0$, then
     \begin{equation*}
         L=\log n-\log k-\log\log(k+1)=\log n+O_A(\log\log n).
\end{equation*}
     Therefore, $L \sim \log n$. Moreover,
     \begin{equation*}
        R \coloneqq \frac{1}{L^2}+\frac{1}{L\log (y_{1}+2)} \ll \frac{1}{\log n}  \left ( \frac{1}{\log n}+\frac{1}{ \log \bar{y}_1} \right) \ll \frac{1}{\log n \log \bar{y}_{1}},
     \end{equation*}
     where, in the last step, we used $\bar{y_1}\ll n$. Moreover,
     \begin{equation*}
         y_{1}/y =  \frac{1}{1- \frac{\log k+ \log\log(k+1)}{\log n }}= 1 +O\left(\frac{\log_{2}n}{\log n}\right ).
     \end{equation*}
     Therefore,
     \begin{equation*}
         y_{1}= y \left(1+O\left( \frac{\log_{2}n}{\log n}\right ) \right).
     \end{equation*}
     Using $L= \log (\xi )+O(\log L)$, we get
     \begin{equation*}
         L= \log \xi  \left(1+O\left( \frac{\log_2 n}{\log n}\right) \right).
     \end{equation*}
     Plugging these estimates into $M = \log \left(C \frac{\xi \log \xi }{L} \right)$, we get
    \begin{align*}
         M = \log \left(\frac{C \xi}{1+O\left(\frac{\log_2 n}{\log n}\right)}\right)&= \log \xi + \log C +O\left(\frac{\log _{2}n}{\log n}\right)\\
         & =  \log(n) - \log \left( \frac{y_{1} \log (y_1+2)}{C}\right)\\[0.5 em]&+O\left(\frac{\log_2n}{\log n}\right).
	     \end{align*}
	     Also,
	     \begin{equation*}
          \log\left(\frac{y_{1} \log (y_1+2)}{C}\right) - \log \left( \frac{y \log \bar{y}}{C} \right)= \log (y_1/y)+ \log \left( \frac{\log  (y_{1}+2)}{\log(\bar y) } \right).
     \end{equation*}
	     Plugging our approximation of $y_1$ into the first summand, we get
       \begin{equation*}
             \log (y_1/y) = \log\left(1+O\left(\frac{\log_2 n}{\log n} \right)\right)= O\left( \frac{\log_{2}n}{\log n} \right).
       \end{equation*}
	       For the second summand, $k\geq 10\log n$ gives $y\geq 10$, so $\bar y=y$ and we obtain
	            \begin{equation*}
            \begin{aligned}
    \log\left(\frac{\log(y_1+2)}{\log y}\right)
    &=\log\left(\frac{\log y+O(E)+O(1/y)}{\log y}\right)\\
    &\ll\frac{E}{\log y}+\frac{1}{y\log y}
    \ll\frac{\log_2 n}{\log n}+\frac{1}{\log y}.
\end{aligned}
	       \end{equation*}
	       Here, $E = \tfrac{ \log_2n}{\log n}$. Overall, we obtain
	       \begin{equation*}
          \log\left(\frac{y_{1} \log (y_1+2)}{C}\right) - \log \left( \frac{y \log \bar{y}}{C} \right) \ll \frac{\log_2 n}{\log n}+\frac{1}{\log \bar y}.
     \end{equation*}
	     Plugging this into our approximation of $M$, we get
	     \begin{equation*}
           \frac{M}{\log n} = 1- \Delta +O\left(  \frac{\log _{2}n}{(\log n)^2}+ \frac{1}{ \log n \log y}\right ),
	       \end{equation*}
	        where
	        \begin{equation*}
	           \Delta = \frac{\log \left(\frac{y \log \bar{ y}}{C} \right)}{\log n}.
\end{equation*}
	       Hence,
	       \begin{equation*}
           \rho = \frac{y}{1-\Delta+ O\left(  \frac{\log _{2}n}{(\log n)^2}+ \frac{1}{ \log n \log y}\right )} \left(1+O(R )\right).
       \end{equation*}
	      We have
	      \begin{equation*}
            \frac{\log y }{\log n} = \frac{\log k - \log_2 n}{\log n
            } = \frac{\log k }{\log n} - \frac{\log _2 n}{\log n } \ll \frac{\log _{2}n}{\log n},
	       \end{equation*}
	       and
	       \begin{equation}
       \label{Delta-approx}
           \Delta = \frac{\log y+\log\log\bar y-\log C}{\log n}\ll \frac{\log_2n}{\log n}.
       \end{equation}
	       Since $\Delta \to 0$ and $R\ll \frac{1}{\log n \log \bar y}$, we get
	       \begin{equation*}
           \rho  = \frac{y}{1-\Delta } \left(1+O\left(  \frac{\log _{2}n}{(\log n)^2}+ \frac{1}{ \log n \log \bar y}\right )\right)
	           .
       \end{equation*}
\end{proof}
\section{Local Expansions}
\label{sec:local_expansions}

With the saddle point shown to exist, we can now expand the generating function locally around it.

\begin{lemma}
\label{lem:ff-lemma3}
Assume the hypotheses of Lemmas~\ref{lem:basicbound} and \ref{lem:diffbounds}.
Let $z=r e^{i\theta}$ with $|\theta|\le \tfrac12$ and $u=\kappa e^{it}$ with
$(1/q)^2 \le \kappa < 1/q$ and $|t|\le \dfrac{\log q}{2\log(\max\{r,\rho\}+2)}$.
Put $v=z-\rho$ and $w=u-\alpha$. At the saddle point we have
\[
\rho\,f_z(\rho,\alpha)=k,\qquad \alpha\,f_u(\rho,\alpha)=n.
\]
Then
\[
\begin{aligned}
f(z,u)
&= \,f(\rho,\alpha)+\frac{vk}{\rho}+\frac{wn}{\alpha} - \frac{\rho wq}{1-\alpha q}-z\log\left(1-\frac{wq}{1-\alpha q}\right)+\mathcal{E}(v,w)
\end{aligned},
\]
where
\[
\begin{aligned}
\mathcal{E}(v,w)\ \ll\ 
|v|^2\left(\frac{1}{\bar{\rho}}+\frac{1}{\bar{r}}\right)+|w|^2(\bar{\rho}+\bar{r})(\log (\bar{r}\bar{\rho}))^2.
\end{aligned}
\]
\end{lemma}

\begin{proof}
Start from the two-variable Taylor formula with integral remainders:
\[
\begin{aligned}
f(z,u)
&= f(\rho,\alpha)
  + (z-\rho)f_z(\rho,\alpha)
  + (u-\alpha)f_u(\rho,\alpha)
  + I_1 + I_2 + (z-\rho)I_3,\\
I_1&=\int_{\rho}^{z}(z-w)f_{zz}(w,u)\,dw,\quad
I_2=\int_{\alpha}^{u}(u-w)f_{uu}(\rho,w)\,dw,\\
I_3&=\int_{\alpha}^{u}f_{zu}(\rho,w)\,dw.
\end{aligned}
\]
We insert $f_z(\rho,\alpha)=k/\rho$ and $f_u(\rho,\alpha)=n/\alpha$, and use
Lemma~\ref{lem:diffbounds} to estimate $I_{1},I_{2},I_{3}$.
For $I_1$, take $\varphi(s)=(1-s)\rho+sz$, $0\le s\le1$. Its argument lies between $0$ and $\theta$, and
\[
    \cos(1/2)\min\{r,\rho\}\le |\varphi(s)|\le\max\{r,\rho\}.
\]
Thus \eqref{eq:fzz} applies along this segment and gives
\begin{align*}
    I_{1} = \int_{0}^{1}(z-\varphi(t))f_{zz}(\varphi(t),u) \varphi'(t) dt  \ll \int_{0}^{1}|z-\rho |^2 \max_{t\in[0,1]}|f_{zz}(\varphi(t),u)|  dt  \\[5pt]\ll \int_{0}^{1} |z-\rho|^2\left(\frac{1}{\bar{ \rho} \log \bar{ \rho }}+\frac{1}{\bar{ r} \log \bar{r}}\right )  dt\ll  |z-\rho|^2 \left(  \frac{1}{ \bar{\rho}}+\frac{1}{\bar{r}}\right).
\end{align*} 
For $I_2$ and $I_3$, take the real segment from $\alpha$ to $\kappa$, followed by the shorter arc of $|w|=\kappa$ to $u$.
Since $q^{-2}<\alpha<q^{-1}$ by Lemma~\ref{lem:eq_existence}, every point $w$ of this path satisfies
$q^{-2}\le |w|<q^{-1}$ and $|\arg w|\le |t|$. The path length is at most
$|\kappa-\alpha|+\tfrac{\pi}{2}|u-\kappa|\le (1+\pi)|u-\alpha|$, which also bounds $|u-w|$ along the path.
Using \eqref{eq:fuu}, we obtain
\begin{align*}
    I_2
    &=\int_\alpha^u\frac{(u-w)\rho q^2}{(1-qw)^2}\,dw
      +O\!\left(|u-\alpha|^2\bar\rho(\log\bar\rho)^2\right)\\
    &=\rho\left[\frac{\alpha q-uq}{1-\alpha q}
      -\log\left(1+\frac{\alpha q-qu}{1-\alpha q}\right)\right]\\
    &\quad+O\!\left(|u-\alpha|^2(\bar\rho+\bar r)
      (\log(\bar\rho\bar r))^2\right).
\end{align*}
Similarly, using \eqref{eq:fzu}, we obtain
\begin{align*}
    I_3&=\int_\alpha^u f_{zu}(\rho,w)\,dw
      =\int_\alpha^u\left(\frac{q}{1-qw}
        +O(\log(\bar\rho\bar r))\right)\,dw\\
    &=-\log\left(1+\frac{\alpha q-qu}{1-\alpha q}\right)
      +O\bigl(|u-\alpha|\log(\bar\rho\bar r)\bigr).
\end{align*}
 Overall, we get
 \begin{equation*}
     f(z,u)=f(\rho,\alpha)+\frac{vk}{\rho}+\frac{wn}{\alpha} - \frac{\rho wq}{1-\alpha q}-z\log\left(1-\frac{wq}{1-\alpha q}\right)+\mathcal{E},
 \end{equation*}
 where
 \begin{equation*}
      \mathcal{E}\ll|v|^2\left(\frac{1}{\bar{\rho}}+\frac{1}{\bar{r}}\right)+|w|^2(\bar{\rho}+\bar{r})(\log (\bar{r}\bar{\rho}))^2+|v||w| \log(\bar{r}\bar{\rho}).
 \end{equation*}
 Using the AM-GM inequality, we absorb the last term into the first two terms. This completes the proof.

\end{proof}
\begin{lemma}\label{lem:ff-lemma4}
    Under the hypotheses of Lemma~\ref{lem:eq_existence}, for each fixed $A>0$ we have uniformly for
    $2\le k\le A\sqrt{n}$,
    \[
        \alpha^{-n} F(\rho,\alpha) = q^n n^\rho \rho F(\rho) \wf(\rho) \left(1 + O\left(\frac{1}{\log n}\right)\right).
    \]
    The implied constant may depend on $q$ and $A$.
\end{lemma}
\begin{proof}
    Let $g(r,\kappa)= f(r,\kappa)+ r \log (1-q\kappa)$. Then as $\kappa \to 1/q$,
    \begin{align*}
        \exp(g(\rho,\kappa )) &= \prod_{P}\left(1+\frac{\rho\kappa^{\deg(P)}}{1-\kappa^{\deg(P)}}\right)(1-q\kappa)^{\rho} \\
        &=\prod_{P}\left(1+ \frac{\rho\kappa^{\deg(P)}}{1- \kappa^{\deg(P)}} \right) \left(1-\kappa^{\deg(P)} \right)^{\rho} \\
        &\sim \prod_{P}\left(1+\frac{\rho}{q^{\deg(P)}-1} \right)\left(1-q^{-\deg(P)} \right)^{\rho }=F(\rho) \Gamma(\rho+1),
    \end{align*}
    where the $\sim$ step is justified by uniform convergence. From Lemma~\ref{lem:ff-lemma3} and our
    estimates of $\rho$, we get
    \begin{equation*}
        g(\rho,\kappa) = g(\rho,\alpha) + \frac{(\kappa-\alpha)n}{\alpha} - \frac{(\kappa-\alpha)\rho q}{1-\alpha q} + O\left((1-\alpha q)^2\bar\rho(\log\bar\rho)^2\right).
    \end{equation*}
    Since $L\asymp\log n$ and $\rho\ll_A\sqrt n/\log n$ in this range, \eqref{eq:alpha_asymp} gives
    $(1-\alpha q)^2\bar\rho(\log\bar\rho)^2\ll_A1/\log n$.
    Letting $\kappa \to 1/q$, we get
    \begin{align*}
        F(\rho)\Gamma(\rho+1) &= \exp\left(g(\rho,\alpha)+ \frac{(1-\alpha q)n}{\alpha q} - \rho + O\left(\frac{1}{\log n}\right) \right) \\[0.5em]
        &= F(\rho,\alpha)\exp\left(\frac{1-\alpha q}{\alpha q} n\right)e^{-\rho}(1-\alpha q)^{\rho}\left(1+O\left(\frac{1}{\log n}\right)\right).
    \end{align*}
    Notice that
    \begin{align*}
        \exp\left(\frac{(1-\alpha q)n}{\alpha q}\right ) &= \left(\frac{1}{\alpha q}+O\left(\left(\frac{1}{\alpha q}-1\right)^2\right)\right)^n \\[0.5em]
        &=(\alpha q)^{-n}\left(1+ O\left([1-\alpha q]^2\right)\right)^{n} \\[0.5em]
        &=(\alpha q)^{-n} \left(1+O\left(n[1-\alpha q]^2\right)\right).
    \end{align*}
        Here, we used $\alpha q \asymp 1$. Using \eqref{eq:alpha_asymp}, $\rho\ll_A\sqrt n/\log n$, and
        $L\asymp\log n$, we get
        \begin{equation*}
            n(1-\alpha q)^2\asymp  \frac{\rho^2}{n}\ll_A \frac{1}{\log n}.
        \end{equation*}
    Thus,
    \begin{equation*}
        \exp\left(\frac{1-\alpha q}{\alpha q} n\right) = (\alpha q)^{-n}\left(1+O\left(\frac{1}{\log n}\right)\right).
    \end{equation*}
    Next, we estimate $(1-\alpha q)^\rho$:
    \begin{align*}
        (1-\alpha q)^\rho
        &= \left(\frac{\rho}{n} \left(1 + O\left(\frac{\rho \log \bar{\rho}}{n}\right)\right)\right)^\rho \\
        &= \rho^\rho n^{-\rho} \left(1 + O\left(\frac{\rho^2 \log \bar{\rho}}{n}\right)\right)
         = \rho^\rho n^{-\rho} \left(1 + O_A\left(\frac{1}{\log n}\right)\right).
    \end{align*}
    Substituting these back yields:
    \begin{equation*}
        F(\rho)\Gamma(\rho+1) = F(\rho,\alpha) (\alpha q)^{-n} e^{-\rho} \rho^\rho n^{-\rho} \left(1 + O\left(\frac{1}{\log n}\right)\right).
    \end{equation*}
    By definition, $\wf(\rho) = \Gamma(\rho)\rho^{-\rho}e^{\rho}$, which implies
    $\Gamma(\rho+1) = \rho \Gamma(\rho) = \rho \wf(\rho) \rho^\rho e^{-\rho}$. Substituting this into
    the left side and canceling $e^{-\rho} \rho^\rho$ gives:
    \begin{equation*}
        F(\rho) \rho \wf(\rho) = F(\rho,\alpha) (\alpha q)^{-n} n^{-\rho} \left(1 + O\left(\frac{1}{\log n}\right)\right).
    \end{equation*}
    Rearranging for $\alpha^{-n} F(\rho,\alpha)$ completes the proof:
    \begin{equation*}
        \alpha^{-n} F(\rho,\alpha) = q^n n^\rho \rho F(\rho) \wf(\rho) \left(1 + O\left(\frac{1}{\log n}\right)\right).
    \end{equation*}
\end{proof}

\begin{lemma} \label{lemma : approx large k}
    For $n\geq2$ and $(\log n)^2\leq k \leq c_q n/(\log n)^2$, where $c_q>0$ is the suitably small
    constant in Theorem~\ref{thm:main}, we have
    \begin{equation*}
        \rho ^{-k} \alpha^{-n }F(\rho,\alpha)=\frac{q^n}{k!}\exp\left\{ k\left(\log M + \frac{1}{M}+O(R) \right)\right\}.
    \end{equation*}
\end{lemma}
\begin{proof}
Since $c_q\le C_q\log2$ and $\log n\ge\log2$, we have
\begin{equation*}
    k\le\frac{c_q n}{(\log n)^2}\le\frac{C_q n}{\log n}.
\end{equation*}
Thus Lemma~\ref{lem:eq_existence} applies for every $n\geq2$. Using Lemma~\ref{lem:diffbounds}, we have
\begin{align*}
    \log F(\rho,\alpha ) &= \int_{0}^{\rho }f_{z}(r,\alpha ) \, dr = \int _{0}^{\rho} \left[ \log\left(\frac{1}{1-\alpha q} \right)- \log_{2}\bar{r}+\log_{2}q-\gamma+O\left( \frac{1}{\log \bar{r}} \right) \right] dr\\[0.5em]
    &= \rho f_{z}(\rho,\alpha )+O\left(\frac{\rho }{\log \bar{\rho } }\right )= k\left(1+O\left(\frac{\rho }{ k \log \bar{\rho } }\right)\right),
\end{align*}
where we used 
\begin{equation*}
    \int_{0}^{\rho } \log_{2}\bar{r} \,dr = \rho\log_2\bar{\rho} + O\left( \frac{\rho }{ \log \bar{\rho}} \right).
\end{equation*}
Notice that here we have $\rho \asymp k/L \gg \log n$. We use $\bar{\rho}$ only for consistency.
Since $R \gg \frac{1}{L \log \bar{\rho}}$, we get
\begin{equation*}
    \log F(\rho,\alpha ) = k\left(1+O(R) \right).
\end{equation*}
Moreover, using our approximations of $\alpha$, we have 
\begin{equation*}
    \log( (\alpha q)^{-n}) = -n\log(1+\alpha q -1) = n(1-\alpha q)\left(1+O(1-\alpha q) \right).
\end{equation*}
Using our approximations of $1-\alpha q$ and $\rho$, we get 
\begin{equation*}
    \log((\alpha q)^{-n}) = \frac{k}{M}(1+O(1-\alpha q))\left(1+O\left(\frac{\rho \log \bar{\rho}}{n}\right)\right )\left(1+O(R)\right).
\end{equation*}
We always have $1-\alpha q \ll \frac{\rho \log \bar{\rho}}{n}$. Since $\rho\asymp k/L$ and
$\log\bar\rho,\log(y_1+2)\ll\log n$, the upper bound on $k$ gives
\begin{equation*}
    \frac{\rho\log\bar\rho}{n}\ll\frac{k\log n}{nL}\ll\frac{1}{L\log n}\ll R.
\end{equation*}
Therefore, we get that
\begin{equation*}
    \log ((\alpha q)^{-n})= \frac{k}{M}(1+O(R)).
\end{equation*}
Lastly, using
\begin{equation*}
    \log(k!)= k \log k - k +O(\log k),
\end{equation*} 
and our approximations of $\rho$, we get 
\begin{align*}
    \log(\rho^{-k}) &= -k\log k+k\log M +O(kR)\\
    &= -\log(k!)-k+k\log M+O(kR+\log k).
\end{align*}
Since $k \ge (\log n)^2$ and $x \mapsto \frac{(\log x)^2}{x}$ is decreasing for large enough $x$, we obtain 
\begin{equation*}
    \frac{\log k}{kR} \ll \frac{(\log k)^2L}{k} \ll \frac{(\log_2n)^2 \log n }{ (\log n)^2}\ll 1.
\end{equation*}
Therefore, 
\begin{equation*}
    \log(\rho^{-k})= -\log (k!)-k+k \log M +O(kR ).
\end{equation*}
Combining these three approximations proves the lemma. 
\end{proof}

Next, we must bound the ratio of the generating function away from the saddle point to ensure the
tails of the integral are negligible.

 \begin{lemma}\label{lemma:ratioBound}
Under the hypotheses of Theorem~\ref{thm:main},
 there exists a constant $c_6>0$ such that, uniformly for $\theta,t\in[-\pi,\pi]$, with
 $z=\rho e^{i\theta}$ and $u=\alpha e^{it}$, we have
 \begin{equation*}
     \left|\frac{F(z,u)}{F(\rho,\alpha)} \right|
     \leq e^{-c_6k}
     +\left(1+\left(\frac{t}{1-\alpha q}\right)^2\right)^{-c_6\rho}
      e^{-c_6\theta^2k}.
 \end{equation*}
 \end{lemma}
 \begin{proof}
Put $\psi_d=\theta+td$ and
\[
    A_d=\frac{2\alpha^d(1-\cos\psi_d)}
      {(1+\rho\alpha^d/(1-\alpha^d))^2}.
\]
Expanding the squared modulus of each Euler factor and applying the triangle
inequality to the remaining terms gives
\[
    \left|1+\frac{zu^d}{1-u^d}\right|^2
    \le\left(1+\frac{\rho\alpha^d}{1-\alpha^d}\right)^2
      (1-\rho A_d).
\]
Since $0\le\rho A_d\le1$, the inequality $1-x\le e^{-x}$ implies
\begin{align*}
    \left|\frac{F(z,u)}{F(\rho,\alpha)}\right|
    &\le\prod_{d\ge1}(1-\rho A_d)^{\pi(d)/2}\\
    &\le\exp\left(-\frac{\rho}{2}\sum_{d\ge1}\pi(d)A_d\right).
\end{align*}
Write $b=1-\alpha q$, $s=\alpha q=1-b$, and $Y=b^{-15/16}$. The saddle-point
estimates give $b\asymp\rho/n$, $\rho\ll n$, and
$Y\gg(\log n)^{15/8}$. Hence $Y\gg\log(\rho+1)$, and, for sufficiently large
$n$, $d>Y$ implies $\rho\alpha^d/(1-\alpha^d)\le1$. Thus
\[
    A_d\ge\tfrac12\alpha^d(1-\cos\psi_d)\qquad(d>Y).
\]
By \eqref{FCB}, there is a constant $c>0$, depending only on $q$, such that
\begin{equation}\label{eq:FRatio_Fbound}
    \left|\frac{F(z,u)}{F(\rho,\alpha)}\right|\le e^{-c\rho I},
    \qquad
    I=\sum_{d>Y}\frac{s^d}{d}(1-\cos(\theta+td)).
\end{equation}

We first estimate $I$ in terms of $t$. Fix a sufficiently large constant
$C_7>0$. If $|t|\le C_7b$, put $A=(C_7b)^{-1}$. For sufficiently large $n$,
$A>Y$ and $s^d\asymp1$ on $A<d\le2A$. Also $|td|\le2$ there, so
$1-\cos(\theta+td)\gg(\theta+td)^2$, since $|\theta|\le\pi$. Therefore,
\begin{align*}
    I&\gg\frac1A\sum_{A<d\le2A}(\theta+td)^2\\
     &\asymp\int_1^2(\theta+tAx)^2\,dx
      \gg\theta^2+t^2A^2
      \gg(t/b)^2.
\end{align*}
The quadratic-form comparison here is uniform in $\theta,t$, with all sums
taken over integer degrees.

If $|t|>C_7b$, put $D=b^{-1}$ and $D_0=\max(Y,1/|t|)$. Since $s^d\gg1$
on $D_0<d\le D$, we have
\[
    I\gg\sum_{D_0<d\le D}\frac{1-\cos(\theta+td)}{d}.
\]
Finite geometric sums have modulus $O(1/|t|)$ for $0<|t|\le\pi$.
Summation by parts consequently gives
\[
    \left|\sum_{D_0<d\le D}\frac{e^{itd}}{d}\right|
    \ll\frac{1}{|t|D_0}\le1.
\]
The nonoscillating sum is $\log(D/D_0)+O(1)$, where
\[
    \log(D/D_0)
    =\min\left\{\log\frac{|t|}{b},\frac1{16}\log\frac1b\right\}.
\]
Choose $C_7$ large enough to absorb the bounded error; then take $n$
sufficiently large. Combining the two ranges proves
\begin{equation}\label{eq:I_fBound}
    I\gg\min\left\{\log(1+(t/b)^2),\log(1/b)\right\}.
\end{equation}

We also need the bound
\begin{equation}\label{eq:I_sBound}
    I\gg\theta^2\log(1/b).
\end{equation}
For $|t|\ge b^{31/32}$, this follows from \eqref{eq:I_fBound} and
$|\theta|\le\pi$. For $|t|<b^{31/32}$, put $Z=b^{-31/32}$. On $Y<d\le Z$,
we have $|td|\le1$, $s^d\gg1$, and hence
\[
    I\gg\sum_{Y<d\le Z}\frac{(\theta+td)^2}{d}.
\]
Write
\[
    H=\sum_{Y<d\le Z}\frac1d,\qquad
    N=\sum_{Y<d\le Z}1,\qquad
    M=\sum_{Y<d\le Z}d.
\]
Then $H\asymp\log(Z/Y)=\tfrac1{32}\log(1/b)$ and $N^2/M\ll1$.
Completing the square gives
\[
    \theta^2H+2\theta tN+t^2M
    \ge\theta^2(H-N^2/M)
    \gg\theta^2\log(1/b),
\]
which proves \eqref{eq:I_sBound} for sufficiently large $n$.

Finally, the saddle-point estimates give $k\ll\rho\log(1/b)$.
Combining \eqref{eq:FRatio_Fbound}, \eqref{eq:I_fBound}, and
\eqref{eq:I_sBound}, and decreasing a positive constant $c$ if necessary,
we obtain
\begin{align*}
    \left|\frac{F(z,u)}{F(\rho,\alpha)}\right|
    &\le e^{-c\theta^2k}
      \exp\!\left(-c\rho\min\{\log(1+(t/b)^2),\log(1/b)\}\right)\\
    &\le e^{-c\theta^2k}
      \left((1+(t/b)^2)^{-c\rho}+e^{-ck}\right).
\end{align*}
This implies the stated bound.
\end{proof}
\section{Integral Evaluation}
\label{sec:integral_eval}

We now evaluate the Cauchy integral in the range $c_0\log n\le k\le c_q n/(\log n)^2$. We first
record the equivalence of the two forms of the main term; the smaller-$k$ range is handled
separately by \eqref{Sathe-Selberg - poly}.

\begin{lemma}\label{lem:main-equivalence}
For each fixed $A>0$, under the hypotheses of Theorem~\ref{thm:main} and the additional condition
$k\le A\sqrt n$, estimates \eqref{Thm:1.1} and \eqref{Thm:1.2} are equivalent.
\end{lemma}
\begin{proof}
Let $M_1$ and $M_2$ denote the main terms in \eqref{Thm:1.1} and \eqref{Thm:1.2}, respectively. In
this range $L\asymp\log n$. Lemma~\ref{lem:ff-lemma4} gives
\[
    M_1=\frac{q^n}{n}\,\rho F(\rho)
    \frac{n^\rho\rho^{-k}}{k\wf(k)}
    \left(1+O_{q,A}\!\left(\frac1{\log n}\right)\right).
\]
Since $k\wf(k)=k!\,k^{-k}e^k$ and $\rho\log n=k(1+\delta)$, we have the exact identity
\[
    \frac{n^\rho\rho^{-k}}{k\wf(k)}
    =\frac{(\log n)^k}{k!}
    \exp\{k(\delta-\log(1+\delta))\}.
\]
Thus $M_1=M_2(1+O_{q,A}(1/\log n))$. Since $1/L\asymp1/\log n$, either estimate implies the other.
\end{proof}

\begin{lemma}\label{lem:int_eval}
	         Under the hypotheses of Theorem~\ref{thm:main}, with $c_0$ chosen sufficiently large, we have
	         \begin{equation*}
	             \rho^k \alpha^n \pi(n,k) = \frac{1}{(2\pi )^2}\int_{-t_0}^{t_0}\int_{-\theta_0}^{\theta_0}F(\rho e^{i\theta}, \alpha e^{it})e^{-i(\theta k +tn)}d\theta dt +O\left( \frac{(1-\alpha q)F(\rho,\alpha)}{L \sqrt{\rho k}}\right),
	         \end{equation*}
	         where $\theta_0=c_8 \sqrt{\log L/k}$ and $t_0 =c_8(1-\alpha q)L^{1/4} \rho^{-1/2 }$, with $c_8>0$ fixed and sufficiently large.
      \end{lemma}
      \begin{proof}
	          Applying Cauchy's integral formula twice to
	          \begin{equation*}
	              F(z,u)= \sum_{f \in \mathcal{M}}z^{\omega(f)} u^{\deg (f) }
	          \end{equation*}
	          gives
	          \begin{equation*}
	        \rho^k \alpha^n \pi(n,k) = \frac{1}{(2\pi )^2}\int_{-\pi}^{\pi}\int_{-\pi}^{\pi}F(\rho e^{i\theta}, \alpha e ^{it})e^{-i(\theta k +tn)}d\theta dt.
	          \end{equation*}
	          Using Lemma~\ref{lemma:ratioBound}, we get
	          \begin{multline*}
\left| \rho^k \alpha^n \pi(n,k) - \frac{1}{(2\pi)^2} \int_{-t_0}^{t_0} \int_{-\theta_0}^{\theta_0} F(\rho e^{i\theta}, \alpha e ^{it}) e^{-i(\theta k + tn)} d\theta dt \right| \\
\ll F(\rho,\alpha) \left\{ \left( \int_{\theta_0}^\pi \int_{0}^{\pi} + \int_{0}^\pi \int_{t_0}^{\pi} \right) \left[e^{-c_6k} + \left( 1 + \left( \frac{t}{1-\alpha q} \right)^2 \right)^{-c_{6}\rho} e^{-c_{6}\theta^2k}\right] dt\,d\theta \right\}.
\end{multline*}
Since $k\ge c_0 \log n$ and $t_0, \theta_0 \geq 0$ tend to zero,
\begin{equation*}
	    \ll F(\rho,\alpha) \left\{ n^{-c_0 c_6} + \left( \int_{\theta_0}^\pi \int_{0}^{\pi} + \int_{0}^\pi \int_{t_0}^{\pi} \right) \left( 1 + \left( \frac{t}{1-\alpha q} \right)^2 \right)^{-c_{6}\rho} e^{-c_{6}\theta^2k} dt\,d\theta \right\}.
\end{equation*}
By our previous estimates,
\begin{equation*}
	    \frac{(1-\alpha q)}{L \sqrt{\rho k}} \asymp\ \frac{1}{L^{3/2}n} \gg \frac{1}{n(\log n)^{3/2}}.
\end{equation*}
Since $c_0$ can be chosen to be arbitrarily large, we have
\begin{equation*}
	    F(\rho, \alpha)n^{-c_{0}c_6} =O\left( \frac{F(\rho,\alpha )(1-\alpha q)}{L \sqrt{\rho k}}\right).
\end{equation*}
 Next, we have
 \begin{align*}
    &\left(\int_{\theta_0}^{\pi}e^{-c_6\theta^2k}\,d\theta\right)
     \left(\int_0^\pi\left(1+\left(\frac{t}{1-\alpha q}\right)^2\right)^{-c_6\rho}\,dt\right)\\
    &\qquad\ll\frac{e^{-c_6\theta_0^2k}}{\theta_0k}
      \frac{1-\alpha q}{\sqrt\rho}\\
    &\qquad\ll\frac{L^{-c_6c_8^2}}{\sqrt{\log L}}
      \frac{1-\alpha q}{\sqrt{\rho k}}
      \ll\frac{1-\alpha q}{L\sqrt{\rho k}}.
\end{align*}
 Here, $c_8$ is chosen sufficiently large. We used
 \begin{equation*}
	     \int_u^{\infty}(1+v^2)^{-\lambda} \,dv \ll \frac{1}{\sqrt{\lambda}}(1+u^2) ^{- \lambda/2} \quad \text{for }u\ge0,\ \lambda \geq 2,
\end{equation*}
and the standard Gaussian tail inequality. The last term is
\begin{align*}
	    \left(\int_{0}^{\pi}e^{-c_6 \theta^2k }d\theta \right) \left( \int_{t_0}^{\pi }\left(1+\left(\frac{t}{1-\alpha q} \right)^2\right)^{-c_6 \rho }dt\right) &\ll \frac{1-\alpha q}{\sqrt{\rho k}} \left(1+\left(\frac{t_0}{1-\alpha q} \right)^{2}\right) ^{-c_6 \rho/2}\\[0.5 em ]
	    & = \frac{1-\alpha q}{ \sqrt{ \rho k}} \left(1+ \frac{c_8^2 L^{1/2}}{\rho} \right)^{-c_6 \rho /2}.
\end{align*}
To finish the proof, we show that
\begin{equation*}
	    \left(1+ \frac{c_8^2 L^{1/2}}{\rho} \right)^{-c_6 \rho /2} \ll \frac{1}{L}.
\end{equation*}
Choose a sufficiently large fixed $R_0>0$. Since $\rho\asymp k/L$ and
$k\ge c_0\log n$, increasing $c_0$ ensures $\rho\ge R_0$.
To do that, we notice that
\begin{align*}
    \left(1+\frac{c_8^2L^{1/2}}{\rho}\right)^{-c_6\rho/2}
    &=\exp\left(-\frac{c_6\rho}{2}
      \log\left(1+\frac{c_8^2L^{1/2}}{\rho}\right)\right)\\
    &\le\exp\left(-\frac{c_6R_0}{2}
      \log\left(1+\frac{c_8^2L^{1/2}}{R_0}\right)\right)\\
    &\ll L^{-c_6R_0/4},
\end{align*}
where we use the fact that the function $f(u) =  u\log (1+\frac{A}{u})$ is increasing and that
$\rho\ge R_0$. Choose $R_0$ so that $c_6R_0/4\ge1$; this term is then $\ll1/L$. This completes the
proof.
      \end{proof}

      To complete the integral evaluation, we compute the explicit asymptotic for the main integral $J$.

      \begin{lemma}\label{lem:J_eval}
	            Under the hypotheses of Theorem~\ref{thm:main}, define
	            \begin{equation*}
	              J = \frac{1}{(2\pi )^2}\int_{-t_0}^{t_0}\int_{-\theta_0}^{\theta_0}\frac{F(\rho e^{i\theta}, \alpha e ^{it})}{F(\rho,\alpha )}e^{-i(\theta k +tn)}d\theta dt,
	          \end{equation*}
	           where $\theta_0=c_8 \sqrt{\log L/k}$ and $t_0 =c_8(1-\alpha q)L^{1/4} \rho^{-1/2 }$. Then,
	           \begin{equation*}
	               J = \frac{1-\alpha q}{(\alpha q)\rho \wf(\rho)\sqrt{2\pi k}} \left( 1+O\left(\frac{1}{L}\right)\right).
           \end{equation*}
      \end{lemma}
      \begin{proof}
	          By Lemma~\ref{lem:ff-lemma3}, the integrand equals
	          \begin{equation*}
    \exp\left(\begin{aligned}
        &\frac{-w\rho q}{1-\alpha q}+(e^{i\theta}-1-i\theta)k
          +(e^{it}-1-it)n\\
        &\quad-\rho e^{i\theta}\log\left(1-\frac{wq}{1-\alpha q}\right)
          +O\left(\theta^2\rho+t^2\rho(\log\rho)^2\right)
    \end{aligned}\right).
\end{equation*}
          
	          Since $w= \alpha(e^{it}-1)$, we get
	          \begin{equation*}
	              \frac{-w \rho q}{1-\alpha q} = \frac{-\alpha it \rho q}{1-\alpha q}+O\left(t^2n\right).
	          \end{equation*}
	              Therefore, the integrand equals
	              \begin{equation*}
	                  \exp\left(\frac{-\alpha i t\rho q}{1-\alpha q}\right)\exp(\psi(\theta ,t)),
              \end{equation*}
	              where
              \begin{align*}   
	                  \psi(\theta ,t) = (e^{i\theta}-1-i\theta)k& - \rho e^{i \theta}\left[\log\left(1-\frac{\alpha it q}{1-\alpha q}\right)+\log\left(1+\frac{\alpha q (1+it-e^{it})}{1-\alpha q -\alpha i t q}\right) \right] \\+ &O\left(\theta^2 \rho + t^2 \rho (\log \rho)^2+t^2n\right).
              \end{align*}
	              Using our estimates, we get
	              \begin{equation*}
	                  \frac{\alpha q (1+it-e^{it})}{1-\alpha q -\alpha i t q} \ll  \frac{t^2}{1-\alpha q} \asymp  \frac{t^2n}{\rho } \xrightarrow[n \to \infty]{}0.
	              \end{equation*}
	              Therefore, we have the estimate
	              \begin{equation*}
	                  \log\left(1+\frac{\alpha q (1+it-e^{it})}{1-\alpha q -\alpha i t q}\right) \ll \frac{t^2n}{ \rho }.
	              \end{equation*}
	              Thus, the integrand equals
	              \begin{equation*}
	                  \left(1-\frac{\alpha i t q}{1-\alpha q}\right)^{-\rho}\exp\left(\frac{-\alpha i t\rho q}{1-\alpha q}\right)\exp\left(\varphi(\theta ,t)\right),
              \end{equation*}
	              where
	              \begin{align*}
                  &\varphi(\theta ,t)= \frac{-\theta^2k}{2} - \frac{i \theta^3k}{6}  - \rho i\theta\log \left( 1 - \frac{\alpha i t q
                  }{1-\alpha q} \right)\\[0.5 em]
	                  &+O\left(\theta^2 \rho + t^2 \rho (\log \rho)^2+t^2n+\theta^4 k+ \rho \theta^2 \log \left(1 +\left |\frac{\alpha t q}{1-\alpha q}\right|\right)\right).
              \end{align*}
	              Using our estimates, we find that $t^2n$ and $t^2 \rho (\log \rho)^2$ are $O(1/L)$, while the
	              remaining terms in the error term, as well as the $\theta^3$ and
	              $\rho i\theta\log \left( 1 - \frac{\alpha i t q
	                  }{1-\alpha q} \right)$ terms, are $o(1)$. Therefore,
	                  \begin{equation*}
	                      e^{\varphi(\theta,t)} = e^{-\theta^2k/2}\left\{1-i\theta^3k/6 - \rho i \theta \log \left(1-\frac{\alpha i tq}{1-\alpha q} \right)+O(H(\theta,t))\right\},
                  \end{equation*}
	                  where
	                  \begin{equation*}
	                      H(\theta,t) =  \theta^6 k^2 +  \rho^2 \theta^2 \left[\log \left( 1 + \left |\frac{\alpha  t q}{1-\alpha q} \right| \right) \right]^2+ \theta^2 \rho +\theta^4k +\rho \theta^2 \log \left(1 +\left |\frac{\alpha t q}{1-\alpha q}\right|\right)+1/L.
                  \end{equation*}
	                  Evaluating the $\theta$ integral of the main term, we get
	                  \begin{equation*}
	                      \int_{- \theta_0}^{\theta_0}e^{-\theta^2k/2} d\theta = \sqrt{\frac{2 \pi}{k}} \left(1+O(e^{-\theta_{0}^2k/2}) \right)= \sqrt{\frac{2 \pi}{k}} \left(1+O\left(\frac{1}{L}\right ) \right).
                  \end{equation*}
	                  Integrating the remaining terms, we obtain cancellation in the $\theta$ and $\theta^3$ terms, and
	                  what remains is
	                  \begin{equation*}
    \begin{aligned}
        &\int_{-\theta_0}^{\theta_0}H(\theta,t)e^{-\theta^2k/2}\,d\theta\\
        &\quad\ll\frac1{\sqrt k}\left\{\frac1k
          +\frac{\rho^2}{k}\left[\log\left(1+\left|\frac{t}{1-\alpha q}\right|\right)\right]^2\right.\\
        &\hspace{7em}\left.
          +\frac\rho k\left(1+\log\left(1+\left|\frac{t}{1-\alpha q}\right|\right)\right)
          +\frac1L\right\},
    \end{aligned}
\end{equation*}
	                  where we used standard bounds on moments of the Gaussian distribution:
	                  \begin{equation*}
	                      \int_{-\infty}^{\infty}\theta^{2m} e^{- \theta^2k/2} d\theta \ll \frac{1}{k^m \sqrt{k}}.
                  \end{equation*}
	                  Furthermore, using $L \ll k$ and $\rho \asymp \frac{k}{L}$, we get
	                  \begin{equation*}
	                      \int_{- \theta_0}^{\theta_0}H(\theta , t)e^{-\theta^2k/2} d\theta \ll \frac{1}{L\sqrt{k}}  \left \{1+ \rho \left[\log \left( 1+ \left|\frac{t}{1-\alpha q} \right| \right)\right]^2  \right\}.
                  \end{equation*}
	                  Hence, we get
	                  \begin{align*}
                      &J= \frac{(1+O(1/L))}{\sqrt{2 \pi k}}  \cdot \frac{1}{2\pi } \int_{- t_0}^{t_0}\left(1-\frac{\alpha i t q}{1-\alpha q}\right)^{-\rho}\exp\left(\frac{-\alpha i t\rho q}{1-\alpha q}\right)dt\\[0.75 em]
	                      &+O\left( \frac{1}{L \sqrt{k}} \int_{-t_0}^{t_0}\left|1-\frac{\alpha itq}{1-\alpha q}\right|^{- \rho } \left(1+ \rho \left[\log \left( 1+ \left|\frac{t}{1-\alpha q} \right| \right)\right]^2  \right) dt \right).
                  \end{align*}
	                  Set $u=\alpha qt/(1-\alpha q)$ and $u_0=\alpha qt_0/(1-\alpha q)$.
We choose $c_0$ sufficiently large that $\rho\ge8$.
If $u_0\le1$, we get the following bound on the integral in the error term,
using $|1-ui|^{-\rho}=(1+u^2)^{-\rho/2}\le e^{-\rho u^2/4}$ for $|u|\le1$:
	                  \begin{align*}
                     \ll (1-\alpha q)&\int_{-u_0}^{u_0}|1-ui|^{- \rho } \left(1+ \rho [\log (1+|u|)]^2 \right)du \ll (1-\alpha q)\int_{-u_0}^{u_0}e^{-\rho u^2 /4 }\left(1+ \rho u^2 \right)du\\[0.5 em]
	                     & \ll \frac{(1-\alpha q)}{\sqrt{\rho }}\int_{-\infty}^{\infty} e^{-u^2/4}(1+ u^2)du  \ll \frac{1-\alpha q}{\sqrt{\rho }}.
                  \end{align*}
	                  Otherwise, when $u_0>1$, we get
	                  \begin{equation*}
    \begin{aligned}
        &\ll(1-\alpha q)\int_0^1|1-ui|^{-\rho}
          \left(1+\rho[\log(1+|u|)]^2\right)\,du\\
        &\quad+(1-\alpha q)\int_1^\infty|1-ui|^{-\rho}
          \left(1+\rho[\log(1+|u|)]^2\right)\,du.
    \end{aligned}
\end{equation*}
	                  The first term is bounded by $\frac{1-\alpha q}{\sqrt{\rho}}$, while the second term is bounded by
	                  \begin{equation*}
	                     \ll (1-\alpha q) 2^{-\rho/4} \int_{1}^{\infty}u^{-\rho/2}(1+\rho u^2)\,du  \ll (1-\alpha q)2^{- \rho /4}.
                  \end{equation*}
	                  Therefore, the integral in the error term is bounded by $\frac{1-\alpha q}{\sqrt{\rho}}$, and
	                  \begin{equation*}
	                      J= \frac{(1+O(1/L))}{\sqrt{2 \pi k}}  \cdot \frac{1}{2\pi } \int_{- t_0}^{t_0}\left(1-\frac{\alpha i t q}{1-\alpha q}\right)^{-\rho}\exp\left(\frac{-\alpha i t\rho q}{1-\alpha q}\right)dt + O\left(\frac{1-\alpha q}{L\sqrt{\rho k}} \right).
                  \end{equation*}
                  Taking $c_0$ sufficiently large, the tail estimate used in
Lemma~\ref{lem:int_eval} gives
\[
    \int_{u_0}^{\infty}|1+it|^{-\rho}\,dt
    \ll\rho^{-1/2}(1+u_0^2)^{-\rho/4}
    \ll\frac{1}{L\sqrt\rho},
\]
since $u_0\asymp L^{1/4}/\sqrt\rho$.
                  Using the formula
	                  \begin{equation*}
	                      \frac{1}{2\pi }\int_{- \infty}^{\infty}(1+it)^{-\rho }e^{it \rho }\,dt = \frac{1}{\rho \wf(\rho )},
                  \end{equation*}
	                  we get
	                  \begin{align*}
    &\frac1{2\pi}\int_{-t_0}^{t_0}
      \left(1-\frac{\alpha itq}{1-\alpha q}\right)^{-\rho}
      \exp\left(\frac{-\alpha it\rho q}{1-\alpha q}\right)\,dt\\
    &\quad=(1-\alpha q)\left\{\frac1{\alpha q\rho\wf(\rho)}
      +O\left(\int_{\frac{\alpha qt_0}{1-\alpha q}}^\infty
        |1+it|^{-\rho}\,dt\right)\right\}\\
    &\quad=(1-\alpha q)\left\{\frac1{\alpha q\rho\wf(\rho)}
      +O\left(\frac1{L\sqrt\rho}\right)\right\}.
\end{align*}
	                  By Stirling's approximation, we have $\rho \wf(\rho) \asymp \sqrt{\rho}$. Therefore,
	                  \begin{align*}
                      J= \frac{(1+O(1/L))}{\sqrt{2 \pi k}} & \cdot \frac{1-\alpha q}{\alpha q \rho \wf(\rho)}\left(1+O\left(\frac{1}{L}\right)\right) + O\left(\frac{1-\alpha q}{L\sqrt{\rho k}} \right)\\[0.5 em]
	                      &= \frac{1-\alpha q}{(\alpha q) \rho  \wf(\rho)\sqrt{2\pi k}} \left(1+ O\left(\frac{1}{L}\right) \right).
                  \end{align*}
      \end{proof}
\begin{proof}[Proof of Theorem~\ref{thm:main}]
The choice $c_q\le C_q\log2$ ensures that Lemma~\ref{lem:eq_existence} supplies the unique saddle
point. Throughout the range $c_0\log n\le k\le c_q n/(\log n)^2$, the preceding integral estimates
give
\begin{equation*}
	           \pi(n,k)=  \frac{F(\rho,\alpha)(1-\alpha q) \rho^{-k}\alpha^{-n}}{(\alpha q) \rho  \wf(\rho)\sqrt{2\pi k}} \left(1+ O\left(\frac{1}{L}\right) \right).
      \end{equation*}
	      Since
	      \begin{equation*}
	          \frac{1-\alpha q}{\rho \sqrt{2\pi k} }= \frac{1}{n k \wf(k)} \left(1+O\left( \frac{1}{\log n }\right) \right) \quad \text{and} \quad \alpha q= 1 + O\left(\frac{1}{L (\log n)^2}\right),
      \end{equation*}
	      we get
	      \begin{equation*}
	          \pi(n,k) = \frac{F(\rho,\alpha) \rho^{-k}\alpha^{-n}}{n k \wf(k) \wf(\rho)} \left(1+ O\left(\frac{1}{L} \right) \right).
      \end{equation*}
Equation~\eqref{Thm:1.2} now follows from Lemma~\ref{lem:main-equivalence} whenever $k\le A\sqrt n$.
\end{proof}

      \begin{proof}[Proof of Corollary~\ref{cor:small-k}]
Put $\ell=\log n$ and $C=e^{-\gamma}\log q$, as above. We may take
\[
    A=B=C^{-1},\qquad
    h=\frac{\log^2(2+y\log y/C)}{\ell^2}.
\]
This expression is real for every $y>0$: indeed, $y\log y\ge-e^{-1}$ and
$C\ge e^{-\gamma}\log2>1/(2e)$. For $1\le k<c_0\ell$, the function $F$ is
positive with bounded logarithmic derivative on the relevant compact interval.
Consequently,
\[
    F\!\left(\frac{k-1}{\ell}\right)
    =F(y)\left(1+O_{q,K}(1/\ell)\right),\qquad
    kh\ll_q1/\ell.
\]
Thus \eqref{cor:1} follows from \eqref{Sathe-Selberg - poly} in this range.

Now suppose $c_0\ell\le k\le K\ell^2$. Increase the fixed constant $c_0$, if
necessary, so that
\[
    \log(y\log y/C)\asymp_q\log y\qquad(y\ge c_0).
\]
Define
\[
    D=\log(y\log y/C),\qquad \Delta=D/\ell,\qquad
    E=\frac{\log\ell}{\ell^2}+\frac{1}{\ell\log y}.
\]
Equation~\eqref{rho acurate approx} gives
\[
    \delta=\frac{\rho-y}{y}
    =\Delta+O_{q,K}(\Delta^2+E),\qquad
    \delta\ll_q\frac{\log y}{\ell}.
\]
Here $y\ll\ell$, so $\Delta^3+\Delta E+E^2\ll_q\ell^{-2}$. Taylor expansion
therefore yields
\begin{equation}\label{exponent approx}
    k\bigl(\delta-\log(1+\delta)\bigr)
    =\frac{k\Delta^2}{2}+O_{q,K}\!\left(\frac{k}{\ell^2}\right).
\end{equation}

To estimate $\rho F(\rho)$, write $H(z)=\log(zF(z))$. Differentiating its
convergent Euler product gives, for real $z\ge c_0$,
\[
    H'(z)=-\frac{\Gamma'(z)}{\Gamma(z)}
    +\sum_{d\ge1}\pi(d)
      \left(\frac{1}{q^d+z-1}+\log(1-q^{-d})\right).
\]
Splitting the sum at $X=\log z/\log q$, the rational terms for $d<X$ and
the combined summands for $d\ge X$ each contribute $O_{q,K}(1/\log z)$.
The polynomial Mertens estimate is
\begin{align*}
    \sum_{d<X}\pi(d)\log(1-q^{-d})
    &=-\log X-\gamma+O_{q,K}(1/X)\\
    &=-\log\log z+\log\log q-\gamma+O_{q,K}(1/\log z).
\end{align*}
Together with $\Gamma'(z)/\Gamma(z)=\log z+O(1/z)$, this gives
\[
    H'(z)=-\log(z\log z/C)+O_{q,K}(1/\log z).
\]
Also, direct differentiation and the same splitting show that
\[
    -H''(z)
    =\left(\frac{\Gamma'}{\Gamma}\right)'(z)
      +\sum_{d\ge1}\frac{\pi(d)}{(q^d+z-1)^2}
    =\frac1z+O_{q,K}\!\left(\frac{1}{z\log z}\right)
    \ll_q\frac1z.
\]
Since $\rho=y(1+\delta)$ and $\delta=o(1)$, Taylor expansion around $y$ now gives
\begin{align*}
    H(\rho)
    &=H(y)-\delta yD
      +O_{q,K}\!\left(\frac{|\delta|y}{\log y}+\delta^2y\right)\\
    &=H(y)-\Delta yD+O_{q,K}\!\left(\frac{k}{\ell^2}\right).
\end{align*}
For the last step we used
\[
    y\left((\Delta^2+E)\log y
      +\frac{|\delta|}{\log y}+\delta^2\right)
    \ll_q\frac{y}{\ell}=\frac{k}{\ell^2}.
\]
Exponentiating, we obtain
\begin{equation}\label{rhoF approximation}
    \rho F(\rho)=yF(y)e^{-\Delta yD}
      \left(1+O_{q,K}\!\left(\frac{k}{\ell^2}\right)\right).
\end{equation}
For sufficiently large $n$, we have $k\le K\ell^2\le\sqrt n$, so \eqref{Thm:1.2} applies.
Substituting \eqref{exponent approx} and \eqref{rhoF approximation} into
\eqref{Thm:1.2}, and using $y=k/\ell$ and $D=\ell\Delta$, gives
\begin{align*}
    \pi(n,k)
    &=F(y)\frac{q^n}{n}\frac{\ell^{k-1}}{(k-1)!}
      \exp\!\left\{-\frac{k\Delta D}{\ell}+\frac{k\Delta^2}{2}\right\}
      \left(1+O_{q,K}\!\left(\frac1\ell+\frac{k}{\ell^2}\right)\right)\\
    &=F(y)\frac{q^n}{n}\frac{\ell^{k-1}}{(k-1)!}e^{-k\Delta^2/2}
      \left(1+O_{q,K}\!\left(\frac1\ell+\frac{k}{\ell^2}\right)\right).
\end{align*}
Finally, for $y\ge c_0$, replacing $\log(y\log y/C)$ by
$\log(2+y\log y/C)$ changes its square by $O_{q,K}(1)$. Thus
$h=\Delta^2+O_{q,K}(\ell^{-2})$, and \eqref{cor:1} follows.
\end{proof}

            \begin{proof}[Proof of Corollary~\ref{cor:large-k}]
	                Substituting Lemma~\ref{lemma : approx large k} into \eqref{Thm:1.1}, we get
	                \begin{equation*}
	                    \pi(n,k) = \frac{q^n}{n \cdot k!} \frac{1}{k\wf(k) \wf(\rho )}\exp\left\{ k\left(\log M +\frac{1}{M}+O(R) \right) \right\}\left(1+O\left(\frac{1}{L }\right) \right).
                \end{equation*}
	                Since $1/L \ll kR$, $k \wf(k) \wf(\rho ) \asymp \sqrt{k/\rho } \asymp \sqrt{
	                L
	                }$, and $\log L \ll kR$, Corollary~\ref{cor:large-k} follows.
            \end{proof}
	            \begin{proof}[Proof of Corollary~\ref{cor:consecutive-k}]
	                First assume $k\ge c_0\log n$, so Theorem~\ref{thm:main} applies at both $k$ and $k+1$. We evaluate
	                the quotient
	                \begin{equation*}
	                   \frac{ F(\rho_1,\alpha_1 ) \rho_1^{-k-1}\alpha_1^{-n}}{F(\rho,\alpha ) \rho ^{-k}\alpha^{-n }},
                \end{equation*}
	                where $(\rho_1,\alpha_1)$ is the saddle point corresponding to $n,k+1$. Fixing $n$, we can regard
	                the saddle point as a smooth function of $k$, with $\rho=\rho(k)$ and $\alpha=\alpha(k)$. We can
	                write the logarithm of the quotient as
	                \begin{align*}
    &\int_k^{k+1}\frac{d}{dm}
      \bigl\{-m\log\rho(m)-n\log\alpha(m)
        +f(\rho(m),\alpha(m))\bigr\}\,dm\\
    &\quad=\int_k^{k+1}\left\{-\log\rho(m)
      +\left(f_z(\rho(m),\alpha(m))-\frac{m}{\rho(m)}\right)\rho'(m)\right.\\
    &\hspace{7em}\left.
      +\left(f_u(\rho(m),\alpha(m))-\frac{n}{\alpha(m)}\right)\alpha'(m)
      \right\}\,dm\\
    &\quad=-\int_k^{k+1}\log\rho(m)\,dm.
\end{align*}
Using our estimates of $\rho$, we get
\begin{align*}
	    \int_{k}^{k+1}- \log (\rho(m))\, dm &= \int_{k}^{k+1} - \log \left( \frac{m}{L}\right) \, dm +O\left(\frac{\log L}{L}\right)  \\[0.5 em]&= \log \left(\frac{L}{k}\right)+O\left(\frac{1}{k}+ \frac{\log L}{L }\right).
\end{align*}
Substituting this into \eqref{Thm:1.1}, we get
\begin{equation*}
	    \frac{\pi(n,k+1)}{\pi(n,k)} = \frac{L}{k} \frac{k\wf(k)\wf(\rho(k))}{(k+1)\wf(k+1)\wf(\rho (k+1))}\left(1+O\left(\frac{1}{k}+\frac{\log L}{L } \right) \right).
\end{equation*}
The estimates for $\rho$ imply
\[
    \frac{\rho(k+1)}{\rho(k)}
    =1+O\!\left(\frac1k+\frac{\log L}{L}\right).
\]
Moreover, the logarithmic derivative of $\wf$ satisfies
\[
    \frac{\wf'(t)}{\wf(t)}
    =\frac{\Gamma'(t)}{\Gamma(t)}-\log t=O(1/t)
\]
for $t$ bounded away from zero. Integrating this bound between $k$ and
$k+1$, and between $\rho(k)$ and $\rho(k+1)$, shows that the quotient of
gamma factors in the preceding display is
$1+O(1/k+\log L/L)$. Since $k\ge c_0\log n$, we get
\begin{equation*}
	     \frac{\pi(n,k+1)}{\pi(n,k)} = \frac{L}{k} \left(1+O\left(\frac{\log L}{L } \right) \right),
\end{equation*}
for $k\ge c_0\log n$. If $1\le k<c_0\log n$, apply \eqref{Sathe-Selberg - poly} at $k$ and $k+1$
with a fixed constant larger than $c_0+1$. Then, since
$L = \log n \left(1+O\left(\frac{\log_{2}n}{\log n}\right) \right)$,
$F(\frac{k}{\log n})= F(\frac{k-1}{\log n})+O(\frac{1}{\log n})$ (where the constant depends on the
range of $k$ under consideration), and $F$ is bounded away from zero, the corollary follows from
Sathe-Selberg.
            \end{proof}
	            \begin{proof}[Proof of Corollary~\ref{cor:degree-shift}]
	                 First suppose $1\le k<c_0\log(2n)$. Put $\ell=\log n$ and $u=\log(1+i/n)$, so $0<u\le\log2$. The
	                 Sathe-Selberg formula applies at both degrees $n$ and $n+i$ with a fixed constant depending only on
	                 $q$, and gives
\begin{align*}
    \frac{\pi(n+i,k)}{q^i\pi(n,k)}
    &=e^{-u}\left(1+\frac{u}{\ell}\right)^{k-1}
      \frac{F((k-1)/(\ell+u))}{F((k-1)/\ell)}
      \left(1+O_q\!\left(\frac1\ell\right)\right)\\
    &=\exp\left\{\left(\frac{k}{\ell}-1\right)u
      +O_q\!\left(\frac1\ell\right)\right\}.
\end{align*}
Here $k\ll_q\ell$, and $F$ has bounded derivative and a positive lower bound on the compact interval
containing its two arguments. Also,
\[
    L=\ell+O_q(\log\ell),\qquad
    \left|\frac{k}{\ell}-\frac{k}{L}\right|u
    \ll_q\frac{ki\log L}{nL^2}.
\]
These estimates prove the claimed formula in this range.

Now suppose $k\ge c_0\log(2n)$. Then $k\ge c_0\log m$ for $n\le m\le n+i$. Since $m/(\log m)^2$ is
increasing for sufficiently large $m$, the upper bound in Theorem~\ref{thm:main} also holds
throughout this interval. We consider the quotient
	                 \begin{equation*}
	                    \frac{\rho_1^{-k} \alpha_1^{-n-i}F(\rho_1,\alpha_1)}{\rho^{-k} \alpha^{-n}F(\rho,\alpha)},
                 \end{equation*}
	                 where we regard the saddle point as a function of $n$, and
	                 \begin{equation*}
	                     \left(\rho_1,\alpha_1\right)= \left(\rho(n+i),\alpha(n+i)\right).
                 \end{equation*}
	                 Using the definition of the saddle point, we find that the logarithm of the quotient equals
	                 \begin{equation*}
	                     \int_{n}^{n_1}-\log (\alpha(m))dm,
	                 \end{equation*}
	                 where $n_1 \coloneqq n+i$. Since $1-\alpha(m)q=o(1)$ uniformly for $n\leq m\leq n_1$, we get
	                 \begin{equation*}
	                     \int_n^{n_1}-\log\alpha(m)\,dm
                         =i\log q + \int_{n}^{n_1}(1-\alpha(m) q)\,dm + E_1,
                 \end{equation*}
	                 where $E_1=\int_{n}^{n_1}O(1-\alpha(m) q)^2dm$.
	                 Using our approximations of $1-\alpha q$, we get
                 \begin{align*}
\int_{n}^{n_1}(1-\alpha(m) q)dm &= \int_{n}^{n_{1}} \frac{\rho(m)}{m}\left(1+O\left(\frac{\rho(m)\log \overline{\rho(m)}}{m} \right) \right)dm\\[0.5 em]&= \int_{n}^{n_1} \frac{\rho(m)}{m}\, dm +E_{2},
\end{align*}
where $|E_{2}|\ll\int_{n}^{n_1} \frac{\rho^2(m)\log \overline{\rho(m)}}{m^2}\, dm$ and $|E_1|\ll\int_{n}^{n_1}\rho^2(m)/m^2\,dm$.
Treating the main term using our approximations of $\rho$, we obtain
\begin{align*}
    \int_{n}^{n_{1}}\frac{\rho(m)}{m}\, dm  &= \int_{n}^{n_1} \frac{k}{L(m)m}\left(1+O\left(\frac{\log L(m)}{L(m)}\right)\right)\, dm\\[0.75 em]
    &= \int _{n}^{n_1}\frac{k}{Lm}\,dm \, \,\left(1+O\left(\frac{L(n_1)-L}{L}\right)\right) \left(1+O\left(\frac{\log L}{L}\right)\right)\\[0.75 em]
	    &=\int _{n}^{n_1}\frac{k}{Lm}\,dm \,\left(1+O\left(\frac{\log L}{L}\right)\right).
\end{align*}
Here, we used the monotonicity of $L(m)$ and $\log x/x$, together with
\begin{equation*}
	    \frac{L(n_1)-L}{L} = \frac{\log(1+i/n)}{L} \ll \frac{\log L}{L},
\end{equation*}
since $i\leq n$.
Evaluating the integral and using our estimates and $|E_{2}| \ll \frac{ki\log L}{nL^2}$, we get
\begin{align*}
	    \int_{n}^{n_1}- \log(\alpha(m))dm &= i\log q +\frac{k}{L} \log \left(1+\frac{i}{n}\right)\left(1+O\left(\frac{\log L}{L} \right)\right).
\end{align*}
From \eqref{eq:rho} and the definition of $M$, we also have $\rho_1/\rho=1+O(1/L)$, hence
$\wf(\rho)/\wf(\rho_1)=1+O(1/L)$.
Substituting these estimates into \eqref{Thm:1.1}, we get
\begin{align*}
    \frac{\pi(n+i,k)}{q^i\pi(n,k)}
    &=\left(1+\frac{i}{n}\right)^{k/L}\frac{1}{1+i/n}
      \frac{\wf(\rho)}{\wf(\rho_1)}
      \exp\left\{O\left(\frac{1}{L}+\frac{ki\log L}{nL^2}\right)\right\}\\[0.5em]
    &=\left(1+\frac{i}{n}\right)^{k/L-1}
      \exp\left\{O\left(\frac{1}{L}+\frac{ki\log L}{nL^2}\right)\right\}.
\end{align*}
	            \end{proof}

\section*{Acknowledgments}
This work was carried out under the supervision of Dr Ofir Gorodetsky.
It is supported by the Israel Science Foundation (grant no.
2088/24).

My advisor, Dr Ofir Gorodetsky, proposed the problem studied in this paper.
I am grateful for his guidance during our regular meetings, which helped me understand
the methods and work through the more difficult parts of the proof.

\section*{AI Statement}
I used AI tools to proofread and polish the manuscript.

\end{document}